\documentclass[12pt,reqno]{amsart}

\usepackage[T1]{fontenc}
\usepackage{lmodern}
\usepackage{amsmath,amssymb,amsthm,mathtools}
\usepackage[letterpaper,margin=1in]{geometry}
\usepackage{microtype}
\usepackage[hidelinks]{hyperref}
\usepackage{cleveref}
\usepackage{tikz}
\usetikzlibrary{arrows.meta}

\newtheorem{mainthm}{Theorem}

\newtheorem{lemma}{Lemma}[section]
\newtheorem{claim}[lemma]{Claim}
\newtheorem{corollary}[lemma]{Corollary}

\newtheorem{definition}{Definition}[section]
\newtheorem{proposition}[lemma]{Proposition}
\numberwithin{equation}{section}

\theoremstyle{definition}
\newtheorem{remark}{Remark}[section]

\newcommand{\Q}{Q_n}
\newcommand{\PP}{\mathbb P}
\newcommand{\EE}{\mathbb E}

\newcommand{\bd}{\partial_{\mathrm e}}
\newcommand{\supp}{\operatorname{supp}}
\newcommand{\rank}{\operatorname{rank}}

\newcommand{\cF}{\mathcal F}

\newcommand{\cA}{\mathcal A}

\newcommand{\R}{\mathbb R}
\newcommand{\F}{\mathcal F}

\newcommand{\Z}{\mathbb Z}

\usepackage{etoolbox}
\usepackage[foot]{amsaddr}
\makeatletter
\patchcmd{\@settitle}{\uppercasenonmath\@title}{}{}{}
\patchcmd{\@settitle}{\bfseries}{\Large\bfseries}{}{}
\patchcmd{\maketitle}{\uppercasenonmath\shorttitle}{}{}{}
\patchcmd{\maketitle}{\@nx\MakeUppercase{\the\toks@}}{\the\toks@}{}{}

\patchcmd{\@setauthors}{\MakeUppercase}{\@firstofone}{}{}
\patchcmd{\@setauthors}{\uppercasenonmath\@tempa}{}{}{}
\patchcmd{\@setauthors}{\footnotesize}{\normalsize}{}{}

\patchcmd{\@setfoot@addresses}{\scshape}{}{}{}
\makeatother

\title{Eigenfunctions of Bernoulli Schr\"odinger operators have almost full support}
\author{Shirshendu Ganguly}
\address{Department of Statistics, UC Berkeley, Berkeley, CA, USA.}
\email{sganguly@berkeley.edu}

\author{Asaf Nachmias}
\address{Department of Mathematics, Tel Aviv University, Tel Aviv, Israel.}
\email{asafnach@tauex.tau.ac.il}
\begin{document}
\begin{abstract} We consider a random Schr\"odinger operator on the $d$-dimensional lattice box $\{1,\ldots,n\}^d$ with $d\geq 2$, i.i.d.~fair Bernoulli potentials,  nonzero noise strength and Dirichlet boundary conditions. We prove that with high probability every eigenfunction of this operator has support of size at least $n^d(1- O(n^{-1/8}\mathrm{polylog}(n)))$. As a corollary we get that with high probability all eigenvalues have bounded multiplicity and almost all eigenvalues are simple.
\end{abstract}

\maketitle
%\tableofcontents

\section{Introduction}
Fix an integer $d\geq 2$ and for $n\ge2$ let
\[
 \Q\coloneq\{1,\ldots,n\}^d\subset\mathbb Z^d.
\]
%Write $e_1,\ldots,e_d$ for the coordinate vectors. Two vertices are
%adjacent if their $\ell^1$ distance is one. 
Let $\delta\neq 0$ be fixed and 
$(\omega_x)_{x\in\Q}$ be independent fair Bernoulli random variables, i.e.,
 \[
  \PP(\omega_x=0)=\PP(\omega_x=1)=\frac12.
 \]
Denote by $\Delta$ the discrete Laplacian on $Q_n$
with Dirichlet boundary conditions, that is,
\[
 (\Delta u)(x)=
 \sum_{\substack{y\in\mathbb Z^d\\ \|y-x\|_1=1}}
 (u(x)-u(y)), \qquad x\in Q_n,
\]
where any function $u:Q_n\to\R$ is understood to be
extended by zero outside $Q_n$. Define
\begin{equation}\label{eq:operator}
 H_\omega=\Delta+\delta\,\mathrm{diag}(\omega)
\end{equation}
to be the Schr\"odinger operator corresponding to the
random potentials $(\omega_x)_{x\in Q_n}$.
% Define
% \begin{equation}\label{eq:operator}
%  (H_\omega u)(x)=(2d+\delta\omega_x)u(x)
%        -\sum_{\substack{y\in\Q\\ \|y-x\|_1=1}}u(y),
%        \qquad x\in\Q \, ,
% \end{equation}
% to be the Schr\"odinger operator corresponding to the random potentials $(\omega_x)_{x\in\Q}$. 
% Replacing $(\delta \omega_x)_{x\in \Q}$ by a deterministic potential $(V_x)_{x\in \Q}$ leads to the deterministic counterpart, while in the absence of the potentials one simply has the discrete Laplacian; we will denote them by $H_V$ and $H$ respectively. 
% The operators act on the vector space of functions $u:\Q\to\R$ with Dirichlet boundary conditions, i.e., $u$ is set to be $0$ outside $\Q.$ 
Since $H_\omega$ is real symmetric, all its eigenvalues are real. 
An eigenfunction corresponding to eigenvalue $E\in \R$ is a nonzero function $u:\Q\to\R$ satisfying the Schr\"odinger equation
\begin{equation}\label{schrodingerequation}
H_\omega u=Eu \, .
\end{equation}

The main goal of the paper is to prove that with high probability the support of every eigenfunction contains all but a polynomially small fraction of sites, where, as usual, the {\bf support} of a function is the set of vertices where the function is nonzero. 

\begin{mainthm}\label{thm:realMainThm} For any $d\geq2$ there exists a constant $C_d \in (0,\infty)$  such that with probability tending to $1$ as $n\to \infty$ every eigenfunction $u$ of $H_\omega$ satisfies 
$$ |\supp u| \ge n^d - C_d n^{d-1/8}(\log n)^d \, .$$
In fact, the probability can be taken to be $1-O(n^{-C})$ for any $C>0$ (and $C_d$ may depend also on $C$).
\end{mainthm}

% % We conjecture that in fact a much stronger statement holds. 
% \begin{conjecture}\label{conjecture}
%  For any $\delta\neq 0$ and integer $d\geq 2$, with probability tending to $1$ as $n\to \infty$, every eigenfunction $u$ of $H_\omega$ satisfies
% $$ |\supp u| = n^d \, .$$
% In other words, with high probability, every eigenvector is nonzero at every vertex.     
% \end{conjecture}
% %\noindent {\bf Conjecture.}

The novelty in the statement of Theorem \ref{thm:realMainThm} lies in the discrete nature of the randomness (Bernoulli). Indeed, an argument of Simon \cite{Simon94} shows that if the random potential has a continuous distribution, then all eigenfunctions are nonzero at every vertex of $\Q$, see also \cite{GA2026}. 
\begin{remark} Very recently, ChatGPT Astra 6.3 has produced a proof of the stronger statement that with probability tending to $1$ we have in fact that
\begin{equation}\label{eq:Conjecture}
|\supp u| = n^d \, .
\end{equation}
In other words, with high probability, every eigenvector is nonzero at every vertex.  
However, the proof provided by Astra uses incredibly deep recent results in number theory including the quasi Riemann hypothesis recently verified by OpenAI.
%and other recent results in number theory. 
On the other hand, one of the main objectives of this paper is to develop elementary linear algebraic and probabilistic arguments which we hope will be useful in the future. We have so far been unable to use these methods to prove \eqref{eq:Conjecture}.
%Our proofs here use only elementary linear algebra and probability which we hope will be useful in the future. We were unable to use these methods to prove \eqref{eq:Conjecture}.
\end{remark}

%So in fact Conjecture \ref{conjecture} holds in the continuous setup, see also \cite{GA2026}.  

%The squared magnitude of $u$, properly normalized, gives the spatial distribution of a quantum particle at energy $E$. 

\subsection{Background} 
The random Schr\"odinger equation is a central model in the study of quantum states in disordered media. The discrete nature of both
the underlying space and the randomness in our setting gives rise to
mathematical challenges that are absent in the continuum.
%Often, the discrete nature of the randomness and the base space, i.e., the lattice, in the above model poses new interesting mathematical challenges. 
%While the central focus of this paper is indeed such a question, to motivate things, let us first consider momentarily the analogous continuum model which we refrain from defining formally. 
To motivate Theorem \ref{thm:realMainThm}, we briefly discuss the
analogous continuum model, without introducing it formally.
In the continuum, the classical unique continuation principle
\cite{aronszajn1957,jerison1985} asserts that a solution of the
Schr\"odinger equation with a bounded potential on a connected domain
that vanishes on a nonempty open set must vanish identically.
In fact, vanishing on a set of positive Lebesgue measure suffices.
Quantitative versions of unique continuation go further, providing
lower bounds on the magnitude of solutions or on the measure of
sets on which their absolute value exceeds a prescribed threshold.
Such estimates play a fundamental role in the study of Anderson
localization, most notably in the seminal work of Bourgain and Kenig
\cite{bourgain2005localization}.

In the discrete setting, however, unique continuation in its classical
form fails, giving rise to new mathematical obstacles. For instance, in $d=2$, the function $u:\Q \to \R$ given by 
\begin{equation}\label{counterexample}
u(x_1,x_2)=(-1)^{x_1}\mathbf{1}_{x_1=x_2}
\end{equation}
 satisfies $(\Delta+V)u=0$ for the deterministic constant potential $V\equiv -2d$ (under Dirichlet boundary conditions).
Thus, although $u$ vanishes everywhere outside the diagonal
$\{x_1=x_2\}$, it is not identically zero. This elementary example illustrates the failure of the natural discrete analogue of the classical unique continuation principle, %It is therefore \textcolor{red}{natural} \ganguly{important} to seek
and leads to the compelling question of finding  correct discrete analogues of the unique
continuation principle.

A simple observation, going back to Bourgain
and Klein \cite{bourgain2013bounds} in their pioneering work on the
density of states for random Schr\"odinger operators, is that for any potential, an
eigenfunction on $\{x \in \mathbb Z^d : \|x \|_\infty \leq k\}$ that vanishes on two consecutive concentric boundary
layers of a cube, namely
$$
  \{x\in\mathbb Z^d:\|x\|_\infty=k\}
  \qquad\text{and}\qquad
  \{x\in\mathbb Z^d:\|x\|_\infty=k-1\}
$$
must vanish as well throughout the interior $\{x \in \mathbb Z^d : \|x \|_\infty \leq k\}$.
This follows by recursively applying \eqref{schrodingerequation},
starting from the inner of the two layers and propagating the
vanishing condition inward toward the origin.
Consequently, any eigenfunction $u$ on $\Q$ that is nonzero, say,
at the center of the box must not vanish on a set of cardinality at least of order $n$.
The example in \eqref{counterexample} shows that this lower bound
is sharp in general.

A natural and fundamental question arising from the preceding
discussion is whether such highly sparse eigenfunctions can persist
in the presence of a discrete random potential. In this direction, as a key
ingredient in their proof of Anderson localization, Ding and Smart
\cite[Theorem 1.6]{ding2020localization} established the following
quantitative unique continuation estimate.
In dimension $d=2$, for any fixed energy level $E_0$, with high
probability, every eigenfunction $u$ of $H_{\omega}$ corresponding
to an eigenvalue $E$ satisfying
$|E-E_0| \le e^{-C\sqrt{n\log n}}$ obeys
\begin{equation}\label{ucpDS}
  \#\left\{x\in \Q :
    |u(x)| \ge e^{-Cn\log n}\,
    \|u_{|Q^{(n/2)}}\|_{\ell^\infty}
  \right\}
  \ge \frac{cn^{3/2}}{\sqrt{\log n}}.
\end{equation}
Here $u_{|Q^{(n/2)}}$ denotes the restriction of $u$ to the box of side length $n/2$ centered at the center of $\Q$.
In other words, the estimate guarantees the existence of at least
$\frac{cn^{3/2}}{\sqrt{\log n}}$ sites at which the absolute value
of $u$ is not exponentially smaller compared to its maximum absolute
value over a centered half box.

Subsequent work has established quantitative unique continuation
estimates in higher dimensions. In dimension $d=3$, Li and
Zhang~\cite{li2022anderson} obtained a deterministic estimate
valid for any bounded nonnegative potentials.
More precisely, for any potential $V:\Q\to [0,\infty)$ with
$\|V\|_\infty\le K$, there
exist a universal exponent $p>3/2$ and a constant $C=C(K)>0$
such that for any eigenfunction $u$ of $\Delta+V$
normalized to take the value $1$ at the center of $\Q$, 
\begin{equation}\label{eq:LiZhang}
    \#\{x\in Q_n : |u(x)|\ge e^{-Cn}\} \ge n^p \, .
\end{equation}
Lastly, Li, Liu, and Zhang~\cite[Theorem 3.2, Theorem A.1]{LiLiuZhang}
have recently established a probabilistic unique continuation estimate,
valid in all dimensions $d\ge2$ which improves the right hand side of \eqref{eq:LiZhang} to $\frac{n^d}{(\log n)^d}$, with high probability.\\

% More recently, Li, Liu, and Zhang~\cite[Theorem 3.2]{LiLiuZhang}
% established the following probabilistic unique continuation estimate,
% valid in all dimensions $d\ge2$. Fix $K\ge0$ and an energy $E_0$.
% With high probability, every solution of $H_{\omega}u=Eu$ in $Q_{n}$
% such that
% \[
%   |E-E_0|\le e^{-an},\qquad
%   u(0)=1,\qquad
%   \|u\|_{\ell^\infty}\le e^{Kn}
% \]
% satisfies
% \begin{equation}\label{eq:LiLiuZhang2026}
%   \#\{x\in Q_n : |u(x)|\ge e^{-Cn}\}
%     \ge c\,\frac{n^d}{(\log n)^d}.
% \end{equation}
% In dimension two, this improves the lower bound in \eqref{ucpDS}
% from $n^{3/2}/\sqrt{\log n}$ to $n^2/(\log n)^2$.
% Furthermore, in dimensions $d\ge3$, they show that the same estimate
% holds on a single event simultaneously for all eigenfunctions
% (see \cite[Theorem A.1]{LiLiuZhang}).

While the study of Anderson localization, which was the primary
motivation behind the aforementioned works, calls for quantitative
estimates on the number of sites at which an eigenfunction has
nonnegligible magnitude, even the more basic question of the cardinality
of its support remained far from being fully understood.

%is not 

This is precisely the question addressed by
Theorem \ref{thm:realMainThm} of the present paper.
By focusing on the support of eigenfunctions rather than on the
set of sites at which their absolute values exceed an exponentially
small threshold, we improve the results alluded to above in two aspects. First, we obtain a substantially stronger lower bound on the size of the support, namely, $(1-o(1))n^d$. Secondly, this bound applies to \emph{all} eigenfunctions simultaneously.

% than in the aforementioned papers: with high probability,
% every eigenfunction has almost full support, that is, of cardinality

As we will see in Section \ref{sec:multiplicity}, this result also
has important spectral consequences: almost all eigenvalues are
simple, and the multiplicities of \emph{all} eigenvalues are
bounded by a constant depending only on $d$. Note that \eqref{eq:Conjecture} implies that with high probability all eigenvalues are simple.

%We emphasize 
It is worth emphasizing
that the objectives of the present paper are somewhat
different from those of the aforementioned works on Anderson
localization. In that context, quantitative control of the
magnitude of the eigenfunctions, even at exponentially small scales,
is essential. Our results, which concern exact vanishing, do not
provide such control and should not be viewed as an improvement
in that direction. Rather, our aim is to understand structural
properties shared by all eigenfunctions of a random Schr\"odinger
operator and to develop a collection of elementary geometric,
linear-algebraic, and probabilistic tools for studying such
properties. We hope that these tools will also prove useful in
the future.

% The above results suggest that, with high probability, an $n^d/(\log n)^d$ lower bound ought to hold for the support of any eigenfunction $u$. In the absence of an a priori guarantee that $u(0)\neq0$, the application of the above results requires a not too difficult additional argument.
% However, it  is perhaps natural to expect a significantly stronger result to hold. Towards this we conjecture the following.

\subsection{Related estimates}

The proof of Theorem \ref{thm:realMainThm} follows from the following two estimates which may be of independent interest. 

The first one upper bounds the size of the edge boundary between the support of an eigenfunction and its complement. The second one rules out logarithmically (in $n$) large `islands' of zeros. A straightforward combinatorial argument deduces Theorem \ref{thm:realMainThm} from these statements.

For $S\subset\Q$, its internal edge boundary is
\[
 \bd S=\bigl\{\{x,y\}:x,y\in\Q,\ |x-y|_1=1,
                          \ x\in S,\ y\notin S\bigr\}.
\]
% Edges are unoriented and are counted once. In particular,
% $\bd S=\bd(\Q\setminus S)$. For a function $u$, write
% \[
%  S(u)=\supp u=\{x\in\Q:u(x)\ne0\} .
%  %\qquad Z(u)=\Q\setminus S(u).
% \]

%[An edge-boundary bound in dimension $d$]
\begin{mainthm}[Small edge-boundary of the support]\label{thm:boundary}
For every integer $d\ge2$ and $n$ large enough we have
\begin{equation}\label{eq:main}
 \PP\left(\exists\text{ an eigenfunction }u \text{ of } H_\omega:\
           |\bd \supp u|\geq C_d n^{d-1/8}\right)
       \le \exp\left(-c_d n^{d-5/8}\log n\right) \, ,
\end{equation}
where $c_d,C_d\in(0,\infty)$ are constants depending only on $d$. 
\end{mainthm}
Next, for $z \in \Z^d$ and an integer $R\geq 0$ define the $\ell_1$ ball as 
$$ B(z,R) = \big \{ x \in \Q : \| x- z\|_1 \leq R \big \} \, .$$
\begin{mainthm}[No large island of zeros]\label{thm:noZeroBalls} For any $R\geq 1$
$$ \PP \Big ( \exists\,\, z\in \Q \text{ and an eigenfunction }u \text{ of } H_\omega:\ u=0 \text{ on } B(z,R) \Big ) \leq C_d n^{2d} e^{-c_d R} \, ,$$
where $c_d,C_d>0$ are constants depending only on $d$. 
\end{mainthm}

The main theorem readily follows from the last two theorems as we now show.

\begin{proof}[Proof of Theorem \ref{thm:realMainThm} given Theorems \ref{thm:boundary} and \ref{thm:noZeroBalls}]
Take $R= K_d\log n $, where $K_d$ is a sufficiently
large constant depending only on the dimension $d$. By Theorems~\ref{thm:boundary}
and~\ref{thm:noZeroBalls}, with probability at least $1-n^{-C}$,
every eigenfunction $u$ of $H_\omega$ satisfies
\[
|\bd\supp u|\le C_d n^{d-1/8}
\]
and does not vanish identically on any ball of radius $R$
centered in $\Q$.

Fix such an eigenfunction and write $S=\supp u$.
For every $x\in\Q\setminus S$, there exists $y\in S$
with $\|x-y\|_1\le R$. Taking a shortest path in $\Q$
from $x$ to $y$, we see that $x$ is within distance $R$
of an endpoint of an edge in $\bd S$.
Since every ball of radius $R$ contains at most $C_d R^d$
vertices, it follows that
\[
|\Q\setminus S|
\le C_d R^d|\bd S|
\le C_d'(\log n)^d n^{d-1/8}
=\widetilde{O}(n^{d-1/8}),
\]
where we adopt standard convention $\widetilde{O}$ hides poly-logarithmic factors.  
This proves the theorem. 
\end{proof}

Thus the main effort in this paper is proving Theorems \ref{thm:boundary} and \ref{thm:noZeroBalls}. Their proofs are presented in Sections \ref{sec:Boundary} and \ref{sec:ZeroBalls}. The proofs of these two theorems contain rather distinct ideas. We describe the idea behind the proofs of each of the two theorems in the beginning of their corresponding sections. 

%\subsection{{\bf A conjecture}} We conjecture that in the same setup of Theorem \ref{thm:realMainThm}, for any $\delta>0$ and integer $d\geq 2$, with probability tending to $1$ as $n\to \infty$, every eigenfunction $u$ of $H_w$ satisfies
%$$ |\supp u| = n^d \, .$$
%In other words, with high probability, all eigenfunctions have no zeroes. 

\subsection{Eigenvalues multiplicities} \label{sec:multiplicity}

% The conjecture below Theorem \ref{thm:realMainThm} implies that all eigenvalues are simple with high probability. We are unable to prove the latter statement. However, 

Theorem \ref{thm:realMainThm} together with a short resampling argument yields the following.

\begin{corollary}\label{cor:multiplicity} Under the setup of Theorem \ref{thm:realMainThm} we have:
\begin{enumerate}
    \item With probability tending to $1$, all but $\widetilde{O}(n^{d-1/8})$ of the eigenvalues are simple.  
    \item With probability tending to $1$, \emph{all} eigenvalues are of multiplicity at most $8d+1$.
\end{enumerate}  
\end{corollary}

\begin{remark}
Note that \eqref{eq:Conjecture} implies that all eigenvalues are simple.    
\end{remark}

\begin{proof}[Proof of Corollary \ref{cor:multiplicity}]

Let $\omega^x$ denote the potentials  obtained
from $\omega$ by flipping the Bernoulli variable at $x$. Thus,
\[
H_{\omega^x}=H_\omega\pm\delta e_xe_x^\top \, ,
\]
where the $\pm$ is chosen according to whether $\omega$ is $0$ or $1$ at $x$.
For each eigenvalue $E$ of $H_\omega$, write
\[
V_E(\omega)=\ker(H_\omega-EI),
\qquad m_E(\omega)=\dim V_E(\omega).
\]
%%%We rely on the fact that 
The key observation is that
if there is a vector $u\in V_E(\omega)$ with $u(x)\neq 0$, then $m_E(\omega^x)=m_E(\omega)-1$. Indeed, if $v\in V_E(\omega^x)$, then since $H_\omega$ is symmetric we have 
\begin{equation}\label{eq:rankonekernel}
0 = \langle u , (H_{\omega^x}-EI) v \rangle = \langle (H_\omega -EI) u , v \rangle \pm \delta u(x)v(x) = \pm \delta u(x)v(x) \,  ,
\end{equation}
implying that $v(x)=0$ since $u(x)$ and $\delta$ are nonzero. Thus, $v$ is also an eigenvector of $H_\omega$ and
therefore in this case 
$V_E(\omega^x)=V_E(\omega) \cap e_x^\perp$. Since $e_x^\perp$ has codimension $1$ and does not contain $V_E(\omega)$ we obtain that $m_E(\omega^x)=m_E(\omega)-1$. Define
\[
Z(\omega,x)=
\sum_{\substack{E\in\operatorname{spec}(H_\omega)\\
                 V_E(\omega)\subseteq e_x^\perp}}
m_E(\omega).
\]
Suppose now that $m_E(\omega)\geq 2$. By the aforementioned fact, if all vectors of $V_E(\omega)$ vanish at $x$ (that is,  $V_E(\omega)\subseteq e_x^\perp$),
then $E$ contributes $m$ to $Z(\omega,x)$, otherwise, it contributes $m-1$ to  $Z(\omega^x,x)$. In both cases it contributes at least $m-1$ to their sum. Hence for any $x\in \Q$
\begin{equation}\label{eq:midstep}
\sum_{E\in\operatorname{spec}(H_\omega)}  (m_E(\omega)-1) \leq Z(\omega,x)+Z(\omega^x,x) \, ,    
\end{equation} 

Let $\mathcal{G}$ be the event that every eigenfunction of $H_\omega$ vanishes on at most
$\widetilde{O}(n^{d-1/8})$ vertices. On this event, just by observing an arbitrary
nonzero vector from each eigenspace $V_E(\omega)$ gives
\[
\sum_{x\in \Q} Z(\omega,x)
\leq  \widetilde{O}(n^{d-1/8}) \sum_E m_E(\omega)
=\widetilde{O}(n^{2d-1/8}) \, .
\]
Theorem  \ref{thm:realMainThm} implies that $\PP(\mathcal G) \geq 1-o(n^{-1/8})$. 
Therefore, since $Z(\omega,x) \leq n^d$ for all $\omega$ and $x$ we get that $\EE \sum_x Z(\omega,x)=\widetilde{O}(n^{2d-1/8})$. Since $\omega$ and $\omega^x$ have the same distribution, by \eqref{eq:midstep} we obtain that 
$$n^{d} \EE\left[ \sum_{E\in\operatorname{spec}(H_\omega)}  (m_E(\omega)-1)\right] = \widetilde{O}(n^{2d-1/8}) \, ,$$
concluding the proof of the first assertion by Markov's inequality. 

The second assertion of the corollary follows by a slight amplification of the argument above. For $k\geq 1$ write 
\begin{eqnarray*}
T_k(\omega) &=& \big | \{ E \in \R: m_E(\omega) \geq k \} \big | \, , \\
A_k(\omega,x) &=& \big | \{ E \in \R: m_E(\omega) \geq k \textrm{ and } V_E(\omega) \not\subset e_x^\perp \} \big | \, ,\\
D_k(\omega,x) &=& \big | \{ E\in \R : m_E(\omega) \geq k \textrm { and } V_E(\omega) \subset e_x^\perp \} \big | \, .
\end{eqnarray*}
The same rank-one perturbation argument as above shows that $A_{k+1}(\omega,x)\leq D_k(\omega^x,x)$. Since $\omega$ and $\omega^x$ has the same distribution we obtain that 
$$ \EE \sum_x A_{k+1}(\omega,x) \leq \EE \sum_x D_k(\omega,x) \, .$$
Therefore
\begin{eqnarray*}
n^d \EE T_{k+1}(\omega) &=& \sum_{x} \EE \big [ A_{k+1}(\omega,x) + D_{k+1}(\omega,x) \big ] \\ &\leq& \sum_{x} \EE \big [ D_{k}(\omega,x) + D_{k+1}(\omega,x) \big ] \leq 2\EE  \sum_{x} D_{k}(\omega,x) \, .
\end{eqnarray*}
For any $\omega \in \mathcal G$ we have 
$$ \sum_{x} D_k(\omega,x) \leq \widetilde{O}(n^{d-1/8}) T_k(\omega) \, ,$$
% $$ \sum_{x} A_{k+1}(\omega,x) \geq (1-\widetilde{O}(n^{d-1/8})) n^d T_{k+1}(\omega) \, ,$$
% whereas
so 
\begin{eqnarray*}
n^d \EE T_{k+1}(\omega) &\leq& \widetilde{O}(n^{d-1/8}) \EE T_k(\omega) + 2\PP(\mathcal G^c) n^{2d} \, .
\end{eqnarray*}
By Theorem \ref{thm:realMainThm} the last term is $o(1)$ and so we obtain the recursion 
$$ \EE T_{k+1} \leq \widetilde{O}(n^{-1/8})\EE T_k + o(1) \, .$$
Iterating we obtain $\EE T_{k+1} \leq \widetilde{O}(n^{-k/8})\EE T_1 + o(1) \, ,$
so taking $k=8d+1$ gives $\EE T_{8d+2} = o(1)$ implying by Markov's inequality that with probability tending to $1$ all eigenvalues have multiplicity at most $8d+1$.
\end{proof}    

\subsection{Further remarks}
\begin{enumerate} 
\item Our proof works also applies $H_\omega= A + \delta \mathrm{diag}(\omega)$ for any symmetric matrix $A$ whose off diagonal entries are nonzero precisely on nearest-neighbor edges. We treat the most familiar case $A=\Delta$ to ease the notation. 

\item The proof of Theorem \ref{thm:realMainThm} works with any other level set instead of the support. Precisely, for any constant $a\in \R$, with probability tending to $1$ every eigenfunction $u$ of $H_\omega$ satisfies 
$|\{x \in \Q : u(x) \neq c \}| \geq n^d - \widetilde{O}(n^{d-1/8}) \, .$
Indeed, the proof of Theorem \ref{thm:boundary} works verbatim with any other level set, and Theorem \ref{thm:noZeroBalls} is trivial when $0$ is replaced by any other constant; indeed, if an eigenfunction takes the same nonzero value on all vertices of $B(z,R)$, then all potential values in $B(z,R-1)$ must be equal.

\item We did not attempt to optimize the exponent $-1/8$ appearing in Theorem \ref{thm:realMainThm}.\\
\end{enumerate}

\subsection{AI statement} 
The proofs in this paper were obtained in collaboration with ChatGPT Astra 6.2. Particular effort was directed towards obtaining, with the aid of AI, arguments in their most elegant form, starting from ideas, intuitions, and proof strategies of the authors.

\section{Bounding the boundary of the support: Proof of Theorem \ref{thm:boundary}} \label{sec:Boundary} 
A simple deterministic combinatorial fact (appearing later in \eqref{eq:geometry}) reduces the task to
%%%%Our goal is to show 
showing that with high probability every eigenfunction cannot have  many zero vertices $x$ that have many non-zero value on a neighboring long diagonal line of the form
$$ W(x)= \{x - e_1 + t(-e_1+e_2) : 0 \leq t < \ell \} \, ,$$
where $\ell$ is large (in the proof we will take $\ell=n^{1/2}$). 

% \begin{equation}\label{eq:simple_window} u(x) = B(E,c) + \delta \sum_{y\in W(x)} \omega_y u(y) \, .\end{equation}
In order to do that we consider a larger class of functions obtained by  imposing values $c\in \R^F$ on the left face of the cube $F=\{x \in \Q : x_1=1\}$ and propagate using the eigenvalue equation for some fixed $E\in \R$ to get a function on $\Q$. Note that not all functions obtained this way are eigenfunctions since the eigenvalue equation may not hold on the right face $\{x\in \Q: x_1=n\}$. We propagate the values and expose the random potential bits in a particular order which we explain in detail in the following Section \ref{sec:setup}. This order ensures that 
%%yields 
two useful properties hold: (a) the values of the function on $W(x)$ are determined \emph{without} knowing the potentials on $W(x)$ (in particular they are independent of them);  (b) the random potentials and the values on $W(x)$ determine the value of the function on $x$ itself, with a linear dependency on the potentials, see \eqref{eq:simple_window}.

Once we have \eqref{eq:simple_window}, then it is immediate by the classical Littlewood-Offord lemma \cite{Erdos} that if $W(x)$ contains at least $m$ nonzero values, then the probability that the value at $x$ is $0$ is at most of order $m^{-1/2}$. To make this idea work simultaneously for all $c\in \R^F$ we are also aided by the observation that the value at $x$ is a linear function of $c$; this is crucially used in Lemma \ref{lem:Littlewood-Offord}. In Lemma \ref{lem:AllEnergies} we show how to handle all energies $E\in \R$ simultanouesly. These two lemmas make up the core 
%are the main effort 
of the proof, and in Section \ref{sec:proofBoundary} we use them to wrap up the proof of Theorem \ref{thm:boundary}.

\subsection{Setting up the proof of Theorem \ref{thm:boundary}} \label{sec:setup}
\begin{figure}[t]%[!h] 
\centering
\includegraphics[scale=0.15]{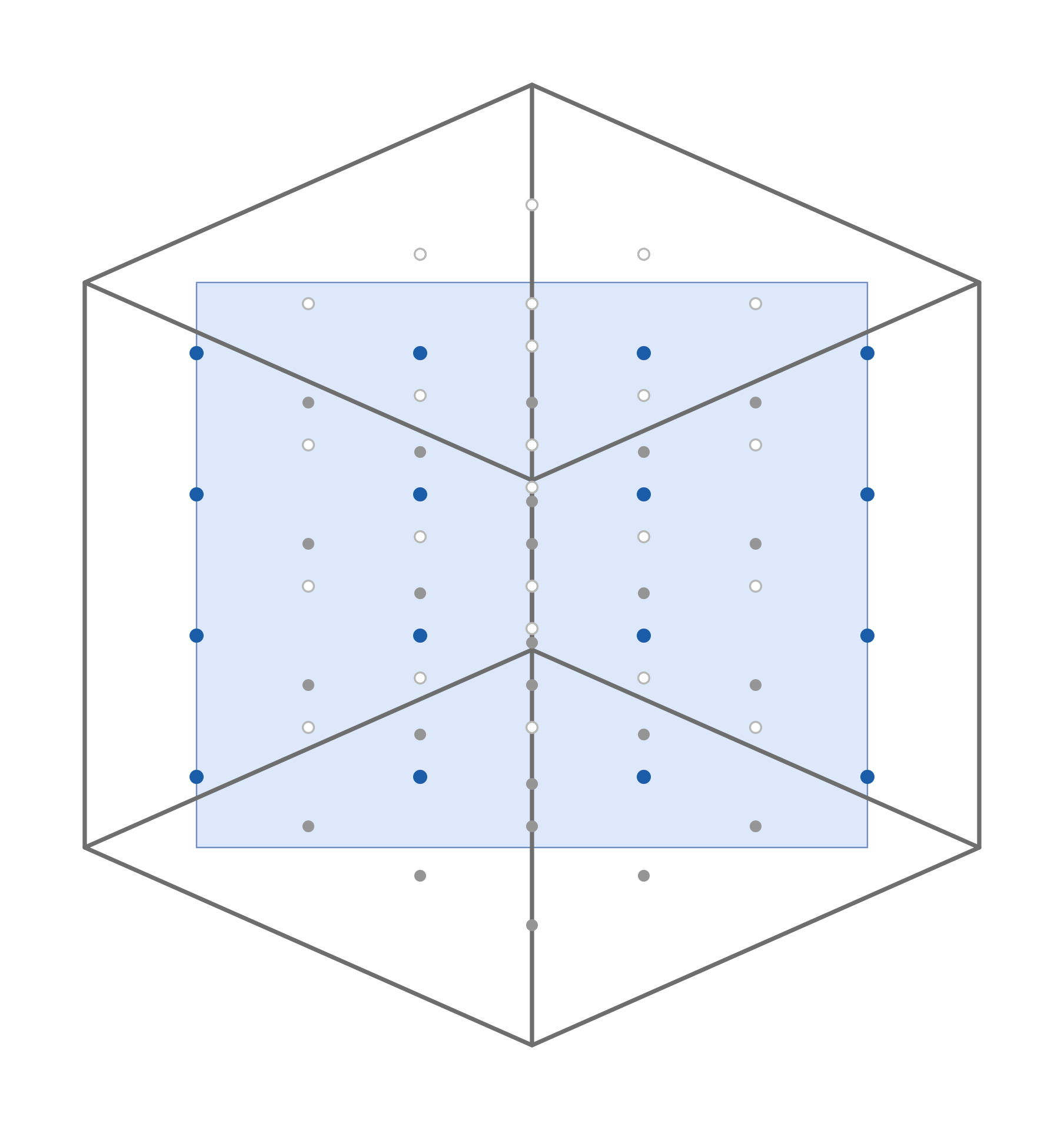}
\caption{\label{Fig:exposure} A slice $i+j=r$ in $\Q$. Our exposure order considers slices in increasing order of $r$, and on each slice we explore over anti-diagonals. The anti-diagonals are explored in increasing order of the first coordinate.}
\end{figure}

%We begin by setting up the proof of . 
Of particular importance will be the following exposure order of the variables in $\{\omega_x\}_{x\in \Q}$. Write $x=(i,j,z)$, where $z\in\{1,\ldots,n\}^{d-2}$ (for $d=2$, the index $z$ is absent) and $v_x=2d+\delta\omega_x$. If $u$ is an $E$-eigenfunction of $H_\omega$ we may  rewrite the eigenvalue equation at the vertex $(i,j,z)$ as
\begin{align}
 u(i+1,j,z)={}&(v_{i,j,z}-E)u(i,j,z)-u(i-1,j,z)\notag\\
 &-u(i,j-1,z)-u(i,j+1,z)
   -\sum_{s=1}^{d-2}\bigl(u((i,j,z-e_s))+u((i,j,z+e_s))\bigr) \, ,
 \label{eq:reconstruction}
\end{align}
where $e_s$ are the standard basis vectors in $\R^{d-2}$ and the last sum is empty when $d=2$. It will be convenient to change the parameterization so we can expose ``diagonal'' faces of the form $\{(i,j,z) : i+j = r\}$ sequentially as $r$ increases, see Figure \ref{Fig:exposure}. To this end we write $r=i+j$ and define 
$$ h_r ( i , z) = u(i,r-i,z) \, ,$$
then \eqref{eq:reconstruction} becomes 
\begin{equation}\label{eq:diagonal-recursion}
 h_{r+1}(i+1,z)+h_{r+1}(i,z)
 =(v_{i,r-i,z} -E)h_r(i,z)-T_r(i,z) \, ,
\end{equation}
where
\[
 T_r(i,z)=h_{r-1}(i-1,z)+h_{r-1}(i,z)
       +\sum_{s=1}^{d-2}\bigl(h_r(i,z- e_s)+h_r(i,z+ e_s)\bigr) \, ,
\]
and again values outside $\Q$ are zero. 

Next we fix energy $E\in \R$ and initial values $c \in \R^F$ for the left face $F=\{x \in \Q : x_1=1\}$. We construct a function $U_{E,c}$ by prescribing 
$U|_F=c$ and applying \eqref{eq:reconstruction} recursively to define $U_{E,c}$ over all the remaining vertices in $\Q$. The resulting function is not necessarily an $E$-eigenfunction (the eigenvalue equation need not hold on vertices with $x_1=n$), however, every nonzero $E$-eigenfunction is of this form with some $c\neq 0$. We slightly abuse notation and write 
\[
 h_r(i,z)=U_{E,c}(i,r-i,z) \, .
\]

% For exposure, use a different order for the same recursion. First
% increase $i+j$, then use lexicographic order on $z$, and within a fixed
% pair $(i+j,z)$ increase $i$. The values on $F$ are regarded as given
% from the outset. When the target is $(i,j,z)$ with $i\ge2$, apply
% \eqref{eq:reconstruction} at $(i-1,j,z)$. The value at $(i-1,j+1,z)$
% has the same sum of first two coordinates as the target but a smaller
% first coordinate in the same slice. Every other required value has a
% smaller sum of first two coordinates. In particular, the transverse
% neighbors have sum $i+j-1$. This verifies that the reconstruction is
% valid in the stated order as well.

% Induction in this order gives a more precise dependence statement.
% A value on the diagonal $x_1+x_2=r+1$, at first coordinate $i$ and
% transverse coordinate $z$, uses only potentials on diagonals with
% sum less than $r$, together with potentials on diagonal $r$ in the
% same slice $z$ at first coordinates less than $i$.
% Indeed, the only same-diagonal predecessor is the value with smaller
% first coordinate just described. The new potential is at
% $(i-1,j,z)$, and every other predecessor uses strictly earlier
% potential diagonals. This proves the induction step.

% A value on the diagonal $x_1+x_2=r+1$, at first coordinate $i$ and
% transverse coordinate $z$, uses only potentials on diagonals with
% sum less than $r$, together with potentials on diagonal $r$ in the
% same slice $z$ at first coordinates less than $i$.

Even though this $U_{E,c}$ is not necessarily an eigenfunction, \eqref{eq:reconstruction} holds by construction at all vertices $x$ with $x_1 < n$ and an important observation follows from it.

\begin{claim}\label{clm:dependence} The value $h_{r+1}(i,z)$ is determined by $E,c$ and the values $\omega_{a,b,z'}$ where either $a+b < r$, or $a+b=r$ but $a<i$.
\end{claim}
\begin{proof}
Keep $E$ and $c$ fixed, and retain the convention that $U_{E,c}$
vanishes outside $Q_n$. For $r \geq 1$ and $1 \leq i \leq n$, set
\[
\mathcal A_{r,i}
=
\bigl\{(a,b,z') \in Q_n : a+b<r\bigr\}
\cup
\bigl\{(a,b,z') \in Q_n : a+b=r,\ a<i\bigr\}.
\]
We prove that $h_{r+1}(i,z)$ is determined by $E$, $c$, and
$(\omega_x)_{x \in \mathcal A_{r,i}}$. We use induction on
$r=1,\ldots,2n-1$, and, for each fixed $r$, induction on $i$. Everything is proved uniformly over $z$.

The case $r=1$ is trivial since $h_2(1,z)=c_{1,1,z}$. Next, fix $2 \leq r \leq 2n-1$, assume the assertion for all diagonal indices \(2\leq s<r\), and prove it for \(r\). The outer induction hypothesis
implies that every value of $h_r$ is determined by $E$, $c$,
and potentials at sites $(a,b,z')$ with $a+b\leq r-1$.
Likewise, every value of $h_{r-1}$ uses only potentials with
$a+b\leq r-2$.
Consequently, this holds for every term in $T_r$.  
% is determined by $E$, $c$,
% and potentials on diagonals strictly earlier than $r$.
% This also covers the transverse-neighbor terms, since the
% outer induction hypothesis holds for all $z$.

We next perform the induction on $i=1,\ldots,n$. At $i=1$, the value
$h_{r+1}(1,z)$ is $c_{1,r,z}$ provided that $(1,r,z)\in Q_n$, and is zero otherwise. Hence the assertion holds at $i=1$. Let $2 \leq i \leq n$ and assume the assertion has been proved for all $i' < i$. If $(i,r+1-i,z)\notin Q_n$, then $h_{r+1}(i,z)=0$, so there
is nothing to prove. Otherwise, put $j=r+1-i$. The site
$(i-1,j,z)$ belongs to $Q_n$ and has first coordinate at most
$n-1$, so \eqref{eq:diagonal-recursion} holds there, yielding
\[
h_{r+1}(i,z)
=
\bigl(2d+\delta\omega_{i-1,j,z}-E\bigr)h_r(i-1,z)
-T_r(i-1,z)
-h_{r+1}(i-1,z).
\]
By the outer induction hypothesis, $h_r(i-1,z)$ and
$T_r(i-1,z)$ use only potentials with $a+b<r$.
By the inner induction hypothesis, $h_{r+1}(i-1,z)$ is
determined by $E$, $c$, and potentials in
$\mathcal A_{r,i-1}\subseteq\mathcal A_{r,i}$. Finally, the only additional potential displayed above is
$\omega_{i-1,j,z}$, whose site satisfies
\[
(i-1)+j=r
\qquad\text{and}\qquad
i-1<i.
\]
Thus this site also belongs to $\mathcal A_{r,i}$.
\end{proof}

Fix an integer $1\le\ell\le n$. Iterating
\eqref{eq:diagonal-recursion} over $\ell$ positions and summing with alternating signs yields
\begin{equation}\label{eq:window-sum}
 h_{r+1}(i,z)=B(E,c)+\delta\sum_{t=i-\ell}^{i-1}
       (-1)^{i-1-t}\omega_{t,r-t,z}h_r(t,z),
\end{equation}
whenever the potential sites lie in $\Q$, and $B(E,c)$ is defined by
\begin{align*}
 B(E,c)=(-1)^\ell h_{r+1}(i-\ell,z)
 +\sum_{t=i-\ell}^{i-1}(-1)^{i-1-t}
       \bigl((2d-E)h_r(t,z)-T_r(t,z)\bigr).
\end{align*}
By Claim \ref{clm:dependence}, every $h_r(t,z)$ and every $T_r(t,z)$ use potential values on diagonals with indices strictly less than $r$. Also, the starting value $h_{r+1}(i-\ell,z)$ uses, on diagonal $r$, only
first coordinates strictly less than $i-\ell$. Consequently, both $B(E,c)$ 
and the coefficients $h_r(t,z)$ on the right hand side of \eqref{eq:window-sum} do not use the random bits $\omega_{t,r-t,z}$ in \eqref{eq:window-sum}. Furthermore, for fixed $E$, they are linear in $c$. We will rely heavily on these two facts in the sequel.

%We consider the variables $\omega_{t,r-t,z}$ in \eqref{eq:window-sum} as a {\bf window} of length $\ell$ (we will later choose $\ell=n^{1/2}$) around the target vertex $(i,r-i+1,z)$ appearing on the left hand side of \eqref{eq:window-sum}. For a vertex $x\in \Q$ let 

Note that in \eqref{eq:window-sum}, the variables $\omega_{t,r-t,z}$ appearing correspond to a {\bf window} of length $\ell$ (we will later choose $\ell=n^{1/2}$) around the target vertex $(i,r-i+1,z)$ appearing on the left hand side of \eqref{eq:window-sum}. Towards this, for a vertex $x\in \Q$ let 
\begin{equation}\label{eq:defWindow}
W(x) = \{x - e_1 + t(-e_1+e_2) : 0 \leq t < \ell \} \, .
\end{equation} 
In the final argument (see Section \ref{sec:proofBoundary}) we will need to consider such windows in all other directions, but due to symmetry, it will be enough to consider a window such as $W(x)$. Using this notation we rewrite \eqref{eq:window-sum} as 
\begin{equation}\label{eq:simple_window} U_{E,c}(x) = B(E,c) + \delta \sum_{y\in W(x)} \epsilon_{x,y} \omega_y U_{E,c}(y) \, ,\end{equation}
where $\epsilon_{x,y}=\pm 1$.   

\begin{definition} Given $E$ and $c$ as above, we say that $x\in \Q$ is {\bf $m$-rich} if there are at least $m$ vertices of $W(x)$ 
%in which the 
where the function $U_{E,c}$ is nonzero.
\end{definition}
    
Next, consider the residue classes 
$$ C_a = \{ x \in Q_n : x_1 = a \mod \ell \} \, ,$$
for each $a=0,\ldots,\ell-1$, and observe that if $x\neq x'$ belong to the same residue class, then $W(x)$ and $W(x')$ are disjoint. 

With this setup in place, we outline the proof. We begin by setting parameters 
\begin{equation} \label{eq:parameters}
\ell = n^{1/2} \qquad m=n^{1/3} \qquad \eta=n^{-1/8} \qquad k={\eta n^d \over \ell} \, .
\end{equation} 
Now, suppose there exists an eigenfunction $u$ of $H_\omega$ with at least $\eta n^d$ zero vertices $x$ that are $m$-rich. Then by the pigeonhole principle, at least one residue class $C_a$ contains at least $k$ zero vertices that are $m$-rich. As mentioned earlier, these vertices must have disjoint windows. We first fix such a tuple $x_1,\ldots,x_k$ (our bounds will be good enough to take a union bound over all choices of such $k$-tuples) and an energy $E$ and estimate the probability that this occurs for some boundary values $c\neq 0$. 

\begin{lemma}\label{lem:Littlewood-Offord} For any $E\in \R$ and $a \in \{0,\ldots, \ell-1\}$ and distinct $x_1,\ldots,x_k \in C_a$ such that $W(x_j)\subset \Q$ for $1\leq j\leq k$ we have
$$ \PP\left(\exists c\in\mathbb R^F \text{ such that } U_{E,c}(x_j)=0 \text{ and } x_j \text{ is } m\text{-rich for all } 1\leq j\leq k \right) \leq 2^k (2/\sqrt{m})^{k-n^{d-1}} \, .
$$    
\end{lemma}

Next we amplify this to all energies $E\in \R$ simultaneously. 

\begin{lemma}\label{lem:AllEnergies}
Fix $a\in\{0,\ldots,\ell-1\}$ and distinct vertices
$x_1,\ldots,x_k\in C_a$ such that $W(x_j)\subset \Q$ for $1\leq j\leq k$.
Then

\begin{eqnarray*}
\mathbb P\bigl(\exists E\in\mathbb R,\ 
c\in\mathbb R^F: %\\[-2mm]
 U_{E,c}(x_j)=0 \, , x_j \text{ is } m\text{-rich }\forall \, 1\leq j\leq k\bigr) 
\le (1+kn^d)2^k (2/\sqrt{m})^{k-1-2n^{d-1}}  .
\end{eqnarray*}

\end{lemma}

%Later:We take a union bound over all possible $a$'s and all possible choices of $x_1,\ldots,x_k \in C_a$. The first has $\ell$ choices, and the second $\binom{n^d/\ell}{k}$. 

In the next two subsections we prove these two lemmas, then use them to complete the proof of Theorem \ref{thm:boundary}.

\subsection{Proof of Lemma \ref{lem:Littlewood-Offord}}
A key step is to reveal potentials in an order so that for any $1\le j\le k$, the coefficients $U_{E,c}(y)$ as well as $B(E,c)$ in the expression \eqref{eq:simple_window} for $x_j$ are determined before the potentials $\{\omega_y: y \in W(x_j)\}$ are revealed.
%We wish to examine the potentials appearing in \eqref{eq:simple_window} successively for $x_1,\ldots,x_k$ so that after exposing the potentials on the right hand side of \eqref{eq:simple_window} for $x_1,\ldots, x_j$, in the equation for $x_{j+1}$ the variables $u(y)$ are already determined (\ganguly{need to expose more}) and the potentials there were unexamined. 

This requires specifying the order in which we reconstruct $U_{E,c}$ given $c$.
We have essentially already seen how to do this in Claim \ref{clm:dependence}. To construct $U_{E,c}$ given its values $c$ on the face $F=\{x : x_1=1\}$, we construct it in lexicographic order first of $x_1+x_2$, then of $(x_3,\ldots,x_d)$ and lastly of $x_1$. In other words, for $z\in \{1,\ldots,n\}^{d-2}$, and in lexicographical order on $z$, we first reveal the value of $U_{E,c}$ at vertices $(2,1,z)$ by applying the eigenvalue equation at $(1,1,z)$ and exposing the potential in these vertices. At each application of the equation there is only one unknown. This handles the $(2,1,z)$ slice. Next we proceed similarly with the $(2,2,z)$ slice by applying the equation on $(1,2,z)$ in lexicographical order of $z$. We then proceed with the $(3,1,z)$ slice by applying the equation at $(2,1,z)$, then the $(2,3,z)$, $(3,2,z)$ and $(4,1,z)$ slices in that order, and so on. 

Assume from now on that $x_1,\ldots,x_k$ are ordered according to this construction order so that $x_i$ is discovered before $x_j$ when $i<j$. For $j=1,\ldots,k$ write $\F_j$ for the $\sigma$-field generated by the potentials on vertices appearing before the earliest element of $W(x_{j})$ in the reconstruction order just defined. So for any $y\in W(x_j)$ we have that $\omega_y$ is independent of $\F_{j}$ and $u(y)$ is measurable with respect to $\F_{j}$. We also write $\F_{k+1}$ for the $\sigma$-field generated by all potentials appearing before $x_{k}$.  

Thus, we may rewrite the $k$ equations of \eqref{eq:simple_window} corresponding to $x_1,\ldots, x_k$ as 
\begin{equation}\label{eq:j_window-sum}
    u_{x_j}(c) = B_{x_j}(c) + \delta \sum_{y \in W(x_j)} \epsilon_{x,y} \omega_y u_y(c) \, ,
\end{equation}
where we switched from $U_{E,c}(x_j)$ to $u_{x_j}(c)$ and from $B(E,c)$ to $B_{x_j}(c)$ to 
emphasize the role of the initial data $c$ as the input. We note in addition that given $\F_{j}$ the coefficients $u_y(c)$ for $y\in W(x_j)$ and $B_{x_j}(c)$ are \emph{linear} functions of $c$.

Let $V_0 = \R^{n^{d-1}}$ and define the successive linear spaces of solutions to the equations above
\[
 V_j=V_{j-1}\cap\ker u_{x_j} \, ,\qquad 1\le j\le k \, .
\]
These are random linear subspaces and $V_j$ is $\F_{j+1}$-measurable. We define the event
%%Let
%%$R_j$ be the event 
$$ R_j \coloneq \Big \{ \exists c\in V_{j-1} : \big | y\in W(x_j) : U_{E,c}(y) \neq 0 \big | \geq m \Big \} \, .$$
%that $V_{j-1}$ contains a vector $v$ for which at least $m$ of the entries $\{v(y)\}_{y\in W(x_j)}$ are non-zero. 
This event is also $\F_{j}$ measurable. 
% since the entries at $W(x_j)$ are determined by potentials in $\F_{j-1}$. 
Given $\F_j$, on $R_j$, choose such a $c$ and denote it by $v_j\in V_{j-1}$. 

When examining the next equation in \eqref{eq:j_window-sum}, there are two possibilities. If $u_{x_j}$ does not vanish identically on $V_{j-1}$, then its kernel
has codimension one there, and
\[
 \dim V_j=\dim V_{j-1}-1 \, .
\]

If the dimension does not decrease, then $V_j=V_{j-1}$. In this case $u_{x_j}$ vanishes on every vector
in $V_{j-1}$ and in particular on $v_j$. The vector $v_j$ was chosen
before the random bits $\{\omega_y\}_{y \in W(x_j)}$ are examined, and since at least $m$ of the coefficients there are nonzero, the Littlewood-Offord Lemma \cite{Erdos} implies that
\begin{equation}\label{eq:no-drop}
 \PP\bigl(R_j\text{ and }V_j=V_{j-1}\mid\cF_{j}\bigr)\le {2 \over \sqrt{m}} \, .
\end{equation}

Suppose now that the event of the lemma occurs. Then $R_j$ occurs for all $j=1,\ldots,k$, and $V_k\ne\{0\}$. Consequently, the dimension can
have decreased by at most $n^{d-1}$ and the event in \eqref{eq:no-drop} occurs at least $k-n^{d-1}$ times. Hence the probability of the event is at most
$$ \sum_{r=k-n^{d-1}}^k {k \choose r} (2/\sqrt{m})^{r} \leq (2/\sqrt{m})^k \sum_{r=0}^k {k \choose r}(2/\sqrt{m})^{-n^{d-1}} = 2^k (2/\sqrt{m})^{k-n^{d-1}} \, ,$$
as required.
\qed

% The bound of Lemma \ref{lem:Littlewood-Offord} is valid for any fixed energy $E\in \R$. The goal of the following lemma is to obtain a bound valid for all energies $E\in \R$ simultaneously. 

\subsection{Proof of Lemma \ref{lem:AllEnergies}} We will use the following elementary linear algebraic fact. 

\begin{claim}\label{clm:maxrank} Let $B_0$ and $B_1$ be matrices of the same dimensions and consider $B(E) = B_0 + E B_1$ for $E\in \R$. Let $r= \max_{E\in \R} \rank B(E)$. Then there exists at most $r$ exceptional values such that for all $E\in \R$ that is not one of these exceptional values, $\rank B(E)=r$.    
\end{claim}
\begin{proof} The statement is trivial if $r=0$. Otherwise, choose $E_0$ so that $\rank B(E_0)=r$ and let $M(E_0)$ be an $r\times r$ submatrix of $B(E_0)$ that is invertible. Denote by $M_1$ and $M(E)$ the submatrix of $B_1$ and $B(E)$ on the same coordinates as $M(E_0)$. Then
$$ M(E) = M(E_0)[ I + (E-E_0)M(E_0)^{-1} M_1] \, .$$
For any $E \neq E_0$, this matrix can be singular only if ${-1 \over E-E_0}$ is an eigenvalue of $M(E_0)^{-1} M_1$ and there are at most $r$ such eigenvalues.
\end{proof}

\begin{proof}[Proof of Lemma \ref{lem:AllEnergies}] As in Lemma \ref{lem:Littlewood-Offord} we assume that $x_1,\ldots, x_k$ are ordered according to their construction order. We abbreviate $W_t=W(x_t)$ for $1\leq t \leq k$ and condition first on all potentials outside
$W_1 \cup\cdots\cup W_k$. We work with this conditional probability
throughout the proof.

For $E \in \R$ and $t\in\{1,\ldots, k\}$, we say that {\bf the first $t$ trials 
\emph{succeed at $E$}} if there exists nonzero $c\in \R^F$, where $F=\{x \in \Q : x_1=1\}$ as before,
 such that
\[
 U_{E,c}(x_j)=0,
 \qquad
 \bigl|\{y\in W_j:U_{E,c}(y)\ne0\}\bigr|\ge m,
 \qquad 1\le j\le t.
\]
Denote this event by $\mathcal P_t(E)$ and note that Lemma \ref{lem:Littlewood-Offord} implies that 
\begin{equation}\label{eq:lemma12-fixed-energy}
 \mathbb P\bigl(\mathcal P_t(E)\bigr)
 \le 2^t (2/\sqrt{m})^{t-n^{d-1}} \wedge 1 \, ,
 \qquad 1\le t\le k.
\end{equation}

The idea is to choose one fixed energy $E_*\in \R$ with the following special property. If the event of the lemma occurs, then either all the $k$ trials succeed at $E_*$, or there is a first trial which fails at $E_*$ but the following trials must succeed at some random energy $E$ that belongs to a list of at most $n^d$ numbers; applying Lemma \ref{lem:Littlewood-Offord} with the union bound over these energies will finish the proof. To obtain the list of at most $n^d$ numbers, we will produce matrices of the form in the above claim which will exhibit a rank reduction from the maximum possible rank.

% Write
% \[
%  p=|F|=n^{d-1},\qquad N=|Q_n|=n^d,
%  \qquad W_j=W(x_j).
% \]

%  The windows are disjoint, so their potential
% bits remain independent and fair. Let $\mathcal F_t$ record the first
% $t$ window blocks, together with the outside values that have already
% been fixed.

We now proceed to explain our choice of  $E_*$. Fix $t \in \{1,\ldots,k\}$ and any values of the potentials on the ${t\ell}$ vertices of the windows $W(x_1),\ldots, W(x_t)$. We denote this partial configuration of potentials by $\omega^{(t)}$ and denote the $\sigma$-algebra generated by it $\F_t$. Note that there are $2^{t\ell}$ choices for $\omega^{(t)}$. %We  view it as deterministic; the values on vertices \emph{after} $x_t$ will not play a role in what follows. 

Next, towards an application of Claim \ref{clm:maxrank} we will define matrices which will track whether there exist functions which satisfy the eigenvalue equations at vertices up to \(x_t\), take the value \(0\) at \(x_t\), and have enough non-zero entries in its window.
Conditioned on $\F_t$ and given $E\in \R$ let $A_{\omega^{(t)}}(E)$ be the matrix with columns indexed by vertices of $Q_n$ so the kernel of $A_{\omega^{(t)}}(E)$ includes all vectors in $\R^{Q_n}$ for which the eigenvalue equation with potentials $\omega^{(t)}$ holds at a vertex $x$ that appears before $x_t$ in the order 
and the value at $x_j$ is $0$ for all $j=1,\ldots,t$. Explicitly, for each such $x$ we add a row with the value $(2d+\delta \omega^{(t)}(x) - E)$ at $x$ and $-1$ at all the neighbors of $x$, and, for each $j=1,\ldots,t$ add an indicator row of the vertex $x_j$. 

We also consider matrices $A_{\omega^{(t)},y}$ for $y\in W_1 \cup \ldots \cup W_t$ in which we add the indicator row of $y$. Consequently, if $u \in \ker A_{\omega^{(t)}}(E)$, then $u$ satisfies the eigenvalue equation at all $x$ appearing before $x_t$ and $u(x_j)=0$ for all $j=1,\ldots, t$. Moreover, by rank-nullity, there exists $u \in \ker A_{\omega^{(t)}}(E)$ with $u_y\neq 0$ if and only if $\rank A_{\omega^{(t)},y}(E) = \rank A_{\omega^{(t)}}(E)+1$.

We note that in each row of all the matrices, $E$ appears as a linear factor. So in particular one can write $A_{\omega^{(t)}}=B_0 + E B_1$ as in Claim \ref{clm:maxrank} and similarly for each of the $A_{\omega^{(t)},y}$. We now apply Claim \ref{clm:maxrank} and obtain $E_* \in \R$ for which \emph{all} the matrices $A_{\omega^{(t)}}(E)$ and $A_{\omega^{(t)},y}(E)$, for the $k$ choices of $t$, the $2^{t\ell}$ choices of $\omega^{(t)}$ and the $t\ell$ choices of $y$, attain their maximal rank. 

The value $E_*$ does not depend on the potentials on the windows $W_1,\ldots,W_k$ (it does depend on the outside potentials that we have already fixed). However, the set of exceptional energies, which by Claim \ref{clm:maxrank} has cardinality at most $n^d$ does depend on $\omega^{(t)}$ and $y$.

Let us now make the central observation. If $r=\rank A_{\omega^{(t)}}(E_*)$ and the first $t$ trials succeed at $E\in \R$ but do \emph{not} succeed at $E_*$, then $\rank A_{\omega^{(t)}}(E)<r$. Indeed, suppose, towards a contradiction, that
$\rank A_{\omega^{(t)}}(E)=r$.
Since the first $t$ trials succeed at $E$, for every
$j\le t$ there are at least $m$ coordinates $y\in W_j$
such that $\rank A_{\omega^{(t)},y}(E)=r+1$. By maximality of the ranks at $E_*$
the same equalities hold at $E_*$.
Thus, for every $j\le t$, there are at least $m$ coordinates of $W_j$ and $m$ possibly different vectors in 
$\ker A_{\omega^{(t)}}(E_*)$ which are nonzero in these coordinates. We would like to find a single vector in the kernel which is non-zero on all these $y$'s simultaneously. Indeed, for any coordinate $y$ for which there exists a vector in $\ker A_{\omega^{(t)}}(E_*)$ which does not vanish on $y$, the subspace of $\ker A_{\omega^{(t)}}(E_*)$ of vectors vanishing on that $y$ is a \emph{proper} subspace of $\ker A_{\omega^{(t)}}(E_*)$. The union of finitely many proper subspaces cannot be all of the kernel. Hence, there exists a vector in the kernel that is nonzero on all the selected coordinates in all the $t$ windows. We deduce that the first $t$ trials succeed at $E_*$ and this is a contradiction to our assumption. Therefore $\rank A_{\omega^{(t)}}(E)<r$.

Claim \ref{clm:maxrank} also provides a set
\[
 \Sigma_t=\{E\in\mathbb R:
             \rank A_{\omega^{(t)}}(E)<\rank A_{\omega^{(t)}}(E_*)\},
 \qquad |\Sigma_t| \le \rank A_{\omega^{(t)}}(E_*) \le n^d,
\]
which, by the preceding observation, satisfied that if $\mathcal P_t(E)$ occurs but not $\mathcal P_t(E_*)$, then $E \in \Sigma_t$. Crucially, $\Sigma_t$ is $\mathcal F_t$-measurable.

We are now ready to conclude the proof. Suppose that the event of lemma occurs and condition on all potentials outside of the windows $W_1,\ldots, W_k$. Then either all the $k$ trials succeeded at $E_*$ or there is a first index $t< k$ for which the first $t$ trials succeed at $E_*$ but not the first $t+1$. We bound the probability of the first by $2^k(2/\sqrt{m})^{k-n^{d-1}}$ using \eqref{eq:lemma12-fixed-energy}. 
For the second possibility, the probability that the first $t$ trials succeed at $E_*$ is bounded by $2^t(2/\sqrt{m})^{t-n^{d-1}}$ again by \eqref{eq:lemma12-fixed-energy}. If in addition the first $t+1$ trials do not succeed, then by our discussion above we deduce that, conditioned on $\F_{t+1}$, there are at most $n^d$ possible energies $E\in \Sigma_{t+1}$ for which the first $t+1$ trials could have succeeded at $E$. Hence, we only need to check these values when continuing with the next $k-t-1$ trials. Since there were $k$ choices for $t$ we conclude that the probability of the second possibility is at most 
$$ k n^d 2^k (2/\sqrt{m})^{k-1-2n^{d-1}} \, ,$$
which together with the bound for the first possibility concludes the proof. 
\end{proof}

\subsection{Proof of Theorem \ref{thm:boundary}} \label{sec:proofBoundary}

% We have defined a window around $x\in Q_n$ by 
% $$ W_1(x) = \{x - e_1 + t(-e_1+e_2) : 0 \leq t \leq \ell \} \, .$$

We will also need to consider windows around $x\in Q_n$ in all other directions; by symmetry they will be treated exactly as $W$ defined in \eqref{eq:defWindow}. To use symmetry we need to consider actual eigenfunctions, not just completions $U_{E,c}$.  For each pair $1\le p<q\le d$, define four windows at a vertex $x$:
\begin{align}
 W_{pq}^{1}(x)&=\{x-e_p+t(-e_p+e_q):0\le t<\ell\},\notag\\
 W_{pq}^{2}(x)&=\{x-e_q+t(e_p-e_q):0\le t<\ell\},\notag\\
 W_{pq}^{3}(x)&=\{x+e_p+t(e_p-e_q):0\le t<\ell\},\notag\\
 W_{pq}^{4}(x)&=\{x+e_q+t(-e_p+e_q):0\le t<\ell\}.
 \label{eq:four-windows}
\end{align}
A window is used only when it is contained in $\Q$. Note that $W_{12}^{1}$ is the window in
\eqref{eq:defWindow}. 

For a a function $u:\Q \to \R$ a vertex $x$ is {\bf rich in window
$(p,q,s)$} if $W_{pq}^{s}(x)\subseteq\Q$ and
\[
 |W_{pq}^{s}(x)\cap \{x : u(x) \neq 0\}|\ge m.
\]

% It is {\bf rich} if this happens for at least one of the $4\binom d2$ orientations above. 

%  Partition its targets by the residue of $x_1$
% modulo $\ell$. In a single residue class, windows in one diagonal of
% one transverse slice are disjoint: their terminal first coordinates
% differ by multiples of $\ell$. Windows in different diagonals or
% different transverse slices are also disjoint.

% Order the targets in a residue class by increasing $x_1+x_2$, then
% lexicographically by the transverse coordinates, then by increasing
% $x_1$. This is the reconstruction order already specified. The same
% order may be used for any subcollection of these targets.

% Condition on all potential bits outside the windows in that
% subcollection. The window blocks remain independent and fair.
% By the dependence statement above, each observed target value is of
% the form~\eqref{eq:window-sum}, with its coefficients determined by
% the preceding selected blocks and the conditioned bits. Its random
% coefficients are $\pm\delta U_{E,c}(y)$ at the sites $y$ of the
% current window. Since $\delta\ne0$, the observation is rich precisely
% when at least $m$ of those vertex values are nonzero.

% Coordinate permutations, interchange of $p$ and $q$, and reflection
% of both coordinates of a pair reduce each of the other orientations
% to $W_{12}^{1}$. They preserve the box, the independent Bernoulli
% law, and the class of arbitrary deterministic diagonals. Thus it is
% enough to establish the probabilistic estimate for $W_{12}^{1}$.

\begin{proposition}\label{prop:rich}
Set
\begin{equation}\label{eq:scales}
 \ell= n^{1/2} \, ,\qquad
 m=n^{1/3}\, ,\qquad
 \eta=n^{-1/8}.
\end{equation}
For each fixed $d\ge2$, there exists a constant $c_d>0$ such that with probability at least
\[
 1- \exp(-c_d n^{d-5/8}\log n) \, .
\]
for every $p,q,s$, every eigenfunction has fewer than $\eta n^d$ rich in window $(p,q,s)$ zero vertices.

\end{proposition}

\begin{proof}
Fix first the window $W_{12}^{1}$. If an eigenfunction has at least $\eta n^d$ rich zero 
vertices in this window, one of the $\ell$ residue classes $C_a = \{ x\in \Q : x_1 = a \mod \ell\}$ for $a\in \{0,\ldots, \ell-1\}$
contains at least
\begin{equation}\label{eq:k}
 k=\frac{\eta n^d}{\ell}
\end{equation}
of them. Each residue class contains at most $n^d/\ell$ vertices, so the number of possible choices for such $k$ vertices is at most 
$$ \binom{n^d/\ell}{k} \leq \Big ({e n^d \over k\ell}\Big )^k = (en^{1/8})^k \, .$$ Taking a union bound over these choices and applying Lemma \ref{lem:AllEnergies} yields that the probability that there exists an eigenfunction that has $\eta n^d$ zero vertices that are $m$-rich in direction $W_{12}^{1}$ is at most 
$$ \ell (e n^{1/8})^k (1+kn^d)2^k (2/\sqrt{m})^{k-1-2n^{d-1}} \, .$$
Since $m^{-1/2}n^{1/8}=n^{-1/24}$ we may upper bound this by
$$ n^{2d+1} (8e n^{-1/24})^k (2/\sqrt{m})^{-1-2n^{d-1}} \, .$$ 
Since $k=n^{d-5/8}$, the term $(8e n^{-1/24})^k$ tends to $0$ much faster than the other two and we get that the desired probability is bounded by 
$$ \exp\big (-c_d n^{d-5/8} \log n\big ) \, ,$$
for some constant $c_d$. Finally, note that since this event is about eigenfunctions, and not about reconstructed functions $U_{E,c}$, it is symmetric with respect the choice of the window and we obtain the same bound for all orientations $W_{pq}^s$. This concludes the proof. 
\end{proof}

\begin{proof}[Proof of Theorem \ref{thm:boundary}] 
% Proposition \ref{prop:rich} together with the following deterministic claim immediately implies Theorem \ref{thm:boundary}. 
Let $S$ be the support of a function $f:\Q \to \R$ and assume that there are at most $R$ vertices that are rich in some window $(p,q,s)$. Then, 
\begin{equation}\label{eq:geometry}
 |\bd S|\le C_d\left(
 R+\frac{mn^d}{\ell}+\ell n^{d-1}\right),
\end{equation}
where $C_d$ depends only on $d$. Given this estimate, plugging in the values of $\ell, m$ and $\eta$ from \eqref{eq:scales}, and taking $R=\eta n^d$ gives Theorem \ref{thm:boundary} by applying Proposition \ref{prop:rich}.

To see why \eqref{eq:geometry} holds, we first discard edges within distance $\ell$ from the boundary, there are at most $\ell n^{d-1}$ of these and these are counted in the last term of \eqref{eq:geometry}. The vertices of all other edges have their windows $W_{pq}^s$ contained in $Q_n$, a requirement of Proposition \ref{prop:rich}. 

Next, the number of edges in $\bd S$ in which the zero endpoint is rich is at most $2dR$, corresponding to the first term in \eqref{eq:geometry}. It remains to bound the number of edges in which the $0$ vertex is \emph{not} rich. 

Assume that $(x,y)\in \bd S$ with $f(x)=0$ and $f(y)\neq 0$ and $x$ is not rich. Fix some $1 \leq p < q \leq d$. If $y = x-e_p$ or $y=x-e_q$, then the union 
\[
 W_{pq}^{1}(x)\cup W_{pq}^{2}(x)
\]
is a consecutive segment of $2\ell$ vertices in the anti-diagonal
through $y$ in the $p,q$ plane (that is, $\{z \in \Q : z_p + z_q = y_p + y_1\}$) and has no more than $2m$ nonzero vertices. 

We now partition every anti-diagonal in the $p,q$ plane into consecutive segments of length $\ell$; the block containing $y$ is contained in the union above so it also contains at most $2m$ nonzero vertices. Thus, every such boundary edge has its endpoint in $S$ belonging to a block of the partition containing no more than $2m$ nonzero vertices. The number of blocks is at most $Cn^2/\ell$ in any fixed $p,q$ plane, so all together at most $C n^d/\ell$ blocks. The number of vertices in each block which belong to $S$ that has a neighbor not in $S$ that is not rich is at most $2m$, so the total number of such vertices is at most $Cmn^d/\ell$. Therefore the total number of boundary edges in which the zero vertex is not rich are at most $C2d mn^d/\ell$, concluding the proof.     
\end{proof}

\section{No zero balls of logarithmic size: proof of Theorem \ref{thm:noZeroBalls}}\label{sec:ZeroBalls}

Let us first set up some notation and definitions, explain the high level strategy 
%proof of Theorem \ref{thm:noZeroBalls}
and then proceed to the details. 

\begin{figure}[t]%[!h] 
\centering
\includegraphics[scale=0.9]{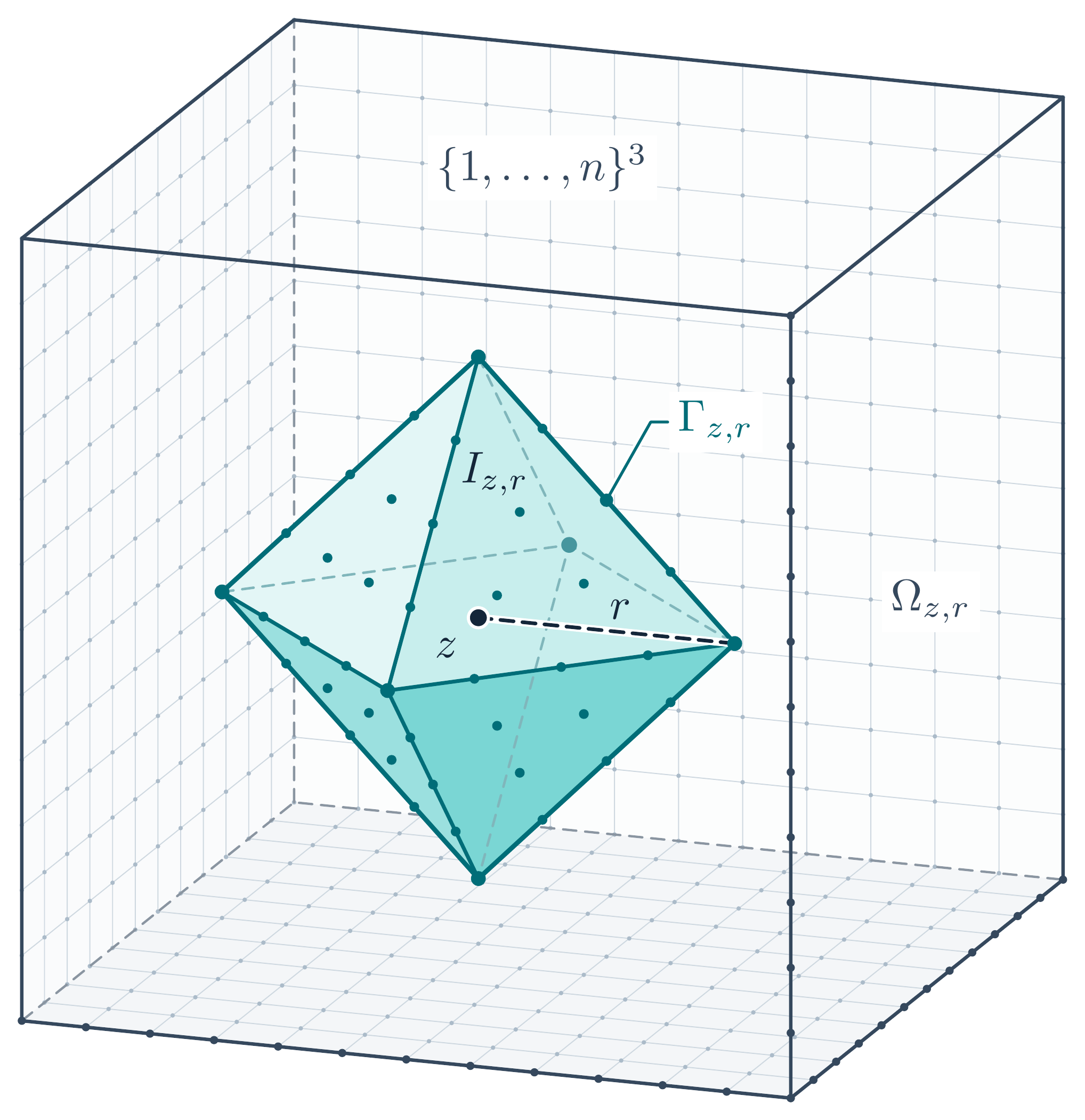}
\caption{\label{Fig:regions} $\Q=I_{z,r}\sqcup\Gamma_{z,r}\sqcup\Omega_{z,r}$.}
\end{figure}

For $z\in\mathbb Z^d$ and an integer $r\geq 0$, define
the ball and its boundary by
\[
B(z,r)=\{x\in\mathbb Z^d:\|x-z\|_1\leq r\},
\qquad
\partial B(z,r) = \{x\in\mathbb Z^d:\|x-z\|_1= r\} \, .
\]
% For $i\in\{1,\ldots,d\}$, $\sigma\in\{-1,1\}$,
% and $1\leq j\leq r$, define the coordinate slices
% and caps
% \[
% S_{i,j}^{\sigma}
% =
% \{x\in\Sigma_r:\sigma x_i=j\},
% \qquad
% C_{i,j}^{\sigma}
% =
% \{x\in\Sigma_r:\sigma x_i\geq j\}.
% \]
% Define also
% \[
% U_j
% =
% \bigcup_{i=1}^d
% \left(S_{i,j}^{+1}\cup S_{i,j}^{-1}\right)
% =
% \{x\in\Sigma_r:|x_i|=j
% \text{ for some }i\},
% \]
% and put
% \[
% L_r=\left\lceil\frac rd\right\rceil.
% \]
It will be convenient to define the intersection of a sphere with our box $\Q$
\[
\Gamma_{z,r}
=
\partial B(z,r) \cap Q_n \, ,
\]
as well as the inner and exterior regions by
\[
I_{z,r}=B(z,r-1)\cap Q_n,
\qquad
\Omega_{z,r}=Q_n\setminus B(z,r) \, ,
\]
so that $\Q=I_{z,r}\sqcup\Gamma_{z,r}\sqcup\Omega_{z,r}$. See Figure \ref{Fig:regions}.

The proof of Theorem \ref{thm:noZeroBalls} will rely on two estimates. First, a deterministic bound on the number of possible supports $S\subset \Gamma_{z,r}$ of a given size. Secondly, an upper bound on the probability that there exists an eigenfunction which vanishes on $I_{z,r}$ and its support intersected with $\Gamma_{z,r}$ is precisely  some arbitrary set $S \subset \Gamma_{z,r}$ in terms of $|S|$.  Given these two, finding the a maximal ball on which an eigenfunction vanishes and taking a union bound will finish the proof in a straightforward manner. 

Our first estimate is deterministic and will in fact bound the number of possible supports of a wider class of functions. The point is that this class is deterministic and that the restriction of any eigenfunction which vanishes on $I_{z,r}$ to $\Gamma_{z,r}$, belongs to it. For $z$ and $r\geq 1$ define the linear space
\[
\mathcal A_{z,r}
=
\left\{
f\in\mathbb R^{\Gamma_{z,r}}:
\sum_{\substack{x\in \Gamma_{z,r}, \,\,  x\sim y}}
 f(x)=0
\quad\text{for every }y\in \Gamma_{z,r-1} 
\right\} \, .
\]
Note that the condition $\sum_{\substack{x\in \Gamma_{z,r}, \,\,  x\sim y}}
 f(x)=0$ for every $y\in \Gamma_{z,r-1} $ is indeed satisfied by any eigenfunction that vanishes on $I_{z,r}$.
\begin{proposition}\label{thm:NumberOfSupports} For any $z \in \Q$ and $r \geq 2$, every linear
subspace $W\subseteq\mathcal A_{z,r}$ has
\begin{equation*}
\dim W
\leq\frac{d^2}{r}|\supp W|\, ,
\end{equation*}
where $\supp W = \bigcup_{f \in W} \supp f$. Also, any nonzero $f\in \mathcal{A}_{z,r}$ has 
$$ |\supp f| \geq {r \over d^2} \, ,$$
and for any $s\geq {r \over d^2}$ 
$$ \Big | \big \{ \supp f : 0 \neq f \in \mathcal{A}_{z,r}, |\supp f|\leq s \big \} \Big | \leq  \exp \Big ( \frac{C_d s \log(r)}{r} \Big ) \, ,$$
where $C_d\in(0,\infty)$ depends only on $d$.
\end{proposition}

In words, the first part of the above proposition says that owing to the linear constraints forced by the definition of $\mathcal{A}_{z,r}$, one gets a factor of $r$ reduction in the dimension compared to the support, up to dimension dependent factors.
For instance, when $d=2$, the spheres are one dimensional, and it is easy to see that $\sum_{\substack{x\in \Gamma_{z,r}, \,\,  x\sim y}}
 f(x)=0$ forces $f$ to be a constant multiple of the alternating sign vector $(1,-1,1,-1,\ldots)$, except for the very edge values. Thus, the space of such functions has dimension of order $1$ with the support size being $r$.  
In fact, for general $d$, our proof will rely on the fact that
%This Theorem follows due to the fact that 
there are at least $r/d$ subsets of $\Gamma_{z.r}$ that are almost disjoint (they cover every element at most $d$ times) and each of which determines $W$. Indeed, knowing the values of a function of $\cA_{z,r}$ on all $x\in \Gamma_{z,r}$ satisfying $|x_i-z_i|=j$ for some $1\leq j \leq \lceil r/d\rceil$  and $1\leq i\leq d$ determines the function. 

Finally, a general bound on the number of possible supports of vectors in  a subspace of $\R^d$ of dimension $h$ in terms of $d$ and $h$ will finish the proof. \\

%These are precisely the set of $x\in \Gamma_{z,r}$ for which $|x_i-z_i|=j$

The second estimate renders the existence of an eigenfunction vanishing on $ I_{z,r}$ with a prescribed support on $\Gamma_{z,r}$ highly unlikely.

\begin{proposition}\label{thm:OneSupport} For any such $z,r$ and $S\subset \Gamma_{z,r}$
$$\PP\Big (\exists\text{ an eigenfunction }u \text{ of } H_\omega:\ u_{| I_{z,r}}=0, \,\,\supp (u_{| \Gamma_{z,r}})= S \Big ) \leq C_d n^d e^{-c_d |S|} \, ,$$ 
where $C_d, c_d$ are positive constants depending only on $d$.
\end{proposition}

We begin by proving Proposition \ref{thm:NumberOfSupports} in Section \ref{sec:countSupports} below. In the following Section \ref{sec:probSupport} we prove Proposition \ref{thm:OneSupport}. We put these together in Section \ref{sec:proofOfNoZeroBalls} and prove Theorem \ref{thm:noZeroBalls}.

\subsection{Bounding the number of supports}\label{sec:countSupports} The desired bounds of Proposition \ref{thm:NumberOfSupports} follow from elementary linear algebra. 

As already indicated, we will rely on the following bound on the number of distinct supports of vectors in an arbitrary subspace of Euclidean space.

\begin{claim}\label{clm:vec_supp} Let $U \subset \R^X$ be a linear subspace of dimension $h \geq 1$. Then 
$$ \Big | \big \{ \supp u : 0 \neq u \in U \big \} \Big | \leq \sum_{j=0}^{h-1} \binom{|X|}{j} \, .$$
\end{claim}
\begin{proof} Let $u\in U$ and write $Z=\{x \in X : u(x)=0\}$ for its zero set. The bound follows from the observation that there exists a set $S \subset Z$ of size at most $h-1$ which determines $\supp u$, i.e., every nonzero vector $v\in U$ which vanishes on $S$ has $\supp v=\supp u$. Indeed, let $\varphi_x \in U^*$ be the coordinate functional $\varphi_x(v)=v(x)$ for $v\in U$. By definition 
$$ \mathrm{span} \{ \varphi_x : x\in Z \} \subset \mathrm{span} \{\varphi_x : \varphi_x(u)=0\} \, ,$$
and the latter subspace has dimension $h-1$ since $\dim U^*=\dim U=h$. Therefore there exists a subset $S\subset Z$ with at most $h-1$ elements so that  that 
$$\mathrm{span} \{\varphi_x : x\in S\} = \mathrm{span} \{\varphi_x : x \in Z\} \, .$$
Consequently, $S$ determines $Z$ and hence determines $\supp u$.
\end{proof}

Let $X$ be a finite set and for a linear subspace $W \subset \R^X$ we write 
$$ \supp W = \{x \in X : \exists w \in W \text{ with } w(x)\neq 0\} = \bigcup_{w \in W} \supp w \, .$$
Also, for any integer $s \in \{1,\ldots, |X|\}$ we write
$$ N_W(s) = \Big | \big \{ \supp w : w \in W , \,\, 0<|\supp w| \leq s \big \} \Big | \, .$$
The next lemma quantifies the already alluded to notion that a small set of determining coordinates causes the support to be significantly larger than the dimension.
\begin{lemma}\label{lem:dim_supp} Let $X$ be a finite set and $V \subset \R^X$ be a linear subspace. Suppose that there exist $L\geq 1$ subsets
$$ U_1, \ldots, U_L \subset X$$ and an integer $B>0$ such that
\begin{itemize}
    \item For each $j\in\{1,\ldots,L\}$ the restriction map $V \to \R^{U_j}$ is injective, and,
    \item Every $x\in X$ belongs to at most $B$ of the sets $U_1,\ldots, U_L$.
\end{itemize}
Then for any linear subspace $W \subset V$ we have 
$$ \dim W \leq {B |\supp W| \over L} \, ,$$
and for any integer $s \in \{1,\ldots, |X|\}$ we have
$$ N_W(s) \leq L(|X|+1)^{2sB/L} \, .$$
\end{lemma}

\noindent{\bf Remark.} This bound is sharp for subspaces $U$ of dimension $h$ where every $h$ coordinates of $X$ determine the vectors of $U$.  For instance, consider the linear space of vectors $(p(1),p(2),\ldots, p(n))$ ranging over all real polynomials of degree at most $h-1$. \\

% The following gives a useful upper bound on $\dim W$ in terms of $|\supp W|$ in the case that $W$ is a subspace of an ambient space with enough symmetries. 

\begin{proof}[Proof of Lemma \ref{lem:dim_supp}] Let $W\subset V$ be a linear subspace and denote $S=\supp W$. Since every element of $W$ vanishes on $X\setminus S$ and the restriction to $\R ^{U_j}$ is injective by our first assumption, we get that
$$ \dim W \leq |U_j \cap S| \, .$$
Summing over $j$ and using the second assumption we obtain
$$ L \dim W \leq \sum_{j=1}^L | U_j \cap S| = \sum_{x \in S}  | \{ j : x \in U_j \}| \leq B |S| \, ,$$
concluding the proof of the first assertion.

For the second assertion, let $w\in W$ be a vector with $\supp w = S_w$ and $|S_w|\leq s$. Then by our second assumption
$$ \sum_{j=1}^L |S_w \cap U_j| \leq sB \, ,$$
so there exists $j \in \{1,\ldots, L\}$ such that $|S_w \cap U_j| \leq \lfloor sB/L \rfloor$. Write $h=\lfloor sB/L \rfloor$. Consider the subspace
$$ W_{j,S_w} = \big \{ u \in W : u_{| U_j \setminus S_w} = 0 \big \} \, ,$$
so that by definition $w \in W_{j,S_w}$. The subspace $W_{j,S_w}$ is determined by $j$ and $S_w \cap U_j$ (since the restriction of $U_j$ is an isomorphism) which has cardinality at most $h$, so there are at most $L(|X|+1)^h$ such subspaces. By the first assumption of the lemma, the restriction to coordinates of $U_j \cap S$ is injective on $W_{j,S_w}$, hence $\dim W_{j,S_w} \leq h$. Now Claim \ref{clm:vec_supp} implies that the number of possible supports in each $W_{j,S_w}$ is at most $(|X|+1)^h$. Multiplying these two bounds finishes the proof. 
\end{proof}

% We wish to use this estimate on the space we now define. For an integer $r\geq1$, write
% \begin{equation}\label{eq:full-trace-cancellation}
%  \Sigma_r=\{x\in\Z^d:\norm{x}_1=r\},
%  \qquad
%  \cT_r=\left\{f\in\R^{\Sigma_r}:
%  \sum_{\substack{x\in\Sigma_r\\x\sim y}}f(x)=0
%  \quad\text{for every }y\in\Sigma_{r-1}\right\}.
% \end{equation}
% Here $\Sigma_0=\{0\}$. Thus $\cT_r$ is the admissible trace space on the full sphere centered at zero. We first prove the estimate for subspaces of $\cT_r$ and then transfer it to the box-truncated space $\cA_{z,r}$ by translation and zero extension.

\subsubsection{Proof of Proposition  \ref{thm:NumberOfSupports}}
Considering Lemma \ref{lem:dim_supp}, we take $X=\Gamma_{z,r}$ and $V = \mathcal{A}_{z,r}$ and subsets of $X$ defined by
$$ U_j = \Big \{ x \in \Gamma_{z,r} : \exists i\in\{1,\ldots,d\} \text{ with } |x_i-z_i|=j \Big \} \, , \qquad 1 \leq j \leq  \left \lceil r/d \right \rceil \, .$$
It is clear that each $x$ belongs to at most $d$ of the sets $U_j$ so the second assumption of the lemma holds with $B=d$. Let us also verify the first assumption of Lemma \ref{lem:dim_supp}. That is, we will now prove that for any $1\leq j\leq\lceil r/d\rceil$ the restriction map
\[
\mathcal{A}_{z,r} \longrightarrow\mathbb{R}^{U_j},
\qquad f\longmapsto f_{|U_j},
\]
is injective. Indeed, suppose that $f\in\mathcal{A}_{z,r}$ vanishes on $U_j$. In particular, $f$ vanishes on $\{x\in\Gamma_{z,r}:\sigma (x_i-z_i)= j\}$ for every $i=1,\ldots,d$ and $\sigma\in \{-1,1\}$. Fix $i\in \{1,\ldots,d\}$ and $\sigma\in\{-1,1\}$. We prove by induction that $f$ vanishes on $\{x\in\Gamma_{z,r}:\sigma (x_i-z_i)\geq j\}$. 

Indeed, suppose that $f$ vanishes on the slice
$\{x\in\Gamma_{z,r}:\sigma (x_i-z_i)=k\}$ for some $j\leq k<r$.
For any $x\in\Gamma_{z,r}$ with $\sigma (x_i-z_i)=k+1$, set
$y=x-\sigma e_i$. Since $x,z\in \Q$ and the step from $x$ to $y$
moves the $i$-th coordinate towards $z_i$,
we have $y\in Q_n$. Moreover,
$\|y-z\|_1=r-1$, so $y\in\Gamma_{z,r-1}$. 

Since $k\geq 1$, the vertex $y-\sigma e_i$
has distance $r-2$ from $z$. Thus every neighbor
$v\in\Gamma_{z,r}$ of $y$ other than $x$
satisfies $\sigma(v_i-z_i)=k$.
By the induction hypothesis, $f(v)=0$ for all
such neighbors. By definition of  $\mathcal{A}_{z,r}$ at $y$ we get
\[
0=\sum_{\substack{v\in\Gamma_{z,r}\\v\sim y}}f(v)
=f(x).
\]
%Since $f$ vanishes on the initial slice %$\sigma x_i=j$,
%induction proves the claim.
Applying this argument to every coordinate $i$ and both signs
$\sigma$, we conclude that $f(x)=0$ whenever
$\max_i|x_i-z_i|\geq j$. But every $x\in\Gamma_{z,r}$ satisfies $\max_i|x_i-z_i| \geq \lceil r/d \rceil \geq j$. Hence $f\equiv0$ on $\Gamma_{z,r}$, proving injectivity.

% By Lemma \ref{lem:dim_supp}, we deduce that for any linear subspace $W \subset \cA_{z,r}$ we have
% $$ \dim W \leq {d^2 |\supp W| \over r} \, ,$$ 
% and for any integer $s\in[1,|X|]$ we have
% $$ N_W(s) \leq r(r)^{2(d-1)rs} \, .$$

We may therefore apply Lemma \ref{lem:dim_supp}
with $B=d$ and $L=\lceil r/d\rceil$.
Its first assertion gives, for every linear
subspace $W\subseteq\mathcal A_{z,r}$,
\begin{equation*}
\dim W
\leq\frac{d^2}{r}|\supp W| \, ,
\end{equation*}
proving the first assertion of the theorem.

In particular, applying this inequality to
$W=\operatorname{span}\{f\}$ for any nonzero
$f\in\mathcal A_{z,r}$, we obtain
$|\supp f|\geq\frac{r}{d^2}$
proving the second assertion of the theorem.

For the third assertion, write $M=|\Gamma_{z,r}|$.
The second assertion of Lemma \ref{lem:dim_supp},
applied with $W=\mathcal A_{z,r}$, gives
\[
N_{\mathcal A_{z,r}}(s)
\leq
\left\lceil\frac rd\right\rceil
(M+1)^{2sd/\lceil r/d\rceil}
\leq r(M+1)^{2d^2s/r}.
\]
Here, if $s$ is not an integer or exceeds $M$,
we apply the lemma with
$\min\{\lfloor s\rfloor,M\}$ instead of $s$.

Since $M=O(r^{d-1})$, we have $\log(M+1)\leq C_d'\log r$.
It follows that
\[
N_{\mathcal A_{z,r}}(s)
\leq
\exp\left(
\log r+\frac{2d^2C'_d s\log r}{r}
\right) \, ,
\]
which concludes the proof since $s \geq r/d^2$. 
\qed\\

We now arrive at the proof of Proposition \ref{thm:OneSupport}.
\subsection{Bounding the probability of a prescribed eigenfunction support}\label{sec:probSupport}

%\subsubsection{Description of the proof of Lemma \ref{thm:OneSupport}.} 
In the previous subsection we dealt only with the ball $B(z,r)$ and showed that the boundary values of functions in $\cA_{z,r}$ (these may not be eigenfunctions, but any eigenfunction which vanishes inside the box must be in $\cA_{z,r}$) exhibit a $1/r$ dimension drop: $r^{d-2}$ instead of dimension of order $r^{d-1}$, and moreover, this $1/r$ dimension drop holds for any linear subspace $W \subset \cA_{z,r}$ where the role of $r^{d-1}$ is replaced by $\supp W$. This particularly fits our needs as we will investigate the subspace  $\cA(S) \subset \cA_{z,r}$ of functions with support contained in some given set $S\subset \Gamma_{z,r}$. Since this has dimension at most $|S|/r$, we can find a subset $P\subset S$ of coordinates of size $|P|\leq |S|/r$ which determines the subspace. The complementary set $J=S\setminus P$ has size $(1-o(1))|S|$.

%\ganguly{Note that each such entry of $J$ is equipped with a random potential. Importantly, the sets $S$ and $P$ are determined independently of them.}   
 
%and among the potentials in the ball $B(z,r)$ we will only examine the potentials on $J$.
%Proposition \ref{thm:OneSupport} relies on the
The second crucial observation is that there is another dimension drop occurring, this time from the exterior of the box, i.e., $\Q \setminus B(z,r)$. We will show that when we propagate an eigenfunction from the external Dirichlet boundary towards $B(z,r)$,
%in the exterior, 
the dimension of the subspace obtained from restricting to $J$ is with high probability at most $(1-c_d)|J|$ where $c_d>0$ depends only on the dimension. This is because for any $x\in J$ a certain configuration of potentials on neighbors of $x$ may force the eigenfunction to vanish on $x$ (see Step 1 in the proof of Proposition \ref{thm:visible-rank}) and these are almost independent events. Thus, after exposing the exterior potentials and conditioning on the highly probable event that this dimension is at most $(1-c_d)|J|$, a natural incompatibility arises. Namely, since we are considering functions with support equals precisely $S$, they are nonzero on $J$. Thus, for the eigenvalue equation to hold, one must have a random linear combination of $|J|$ independent vectors land in a subspace of dimension $(1-c_d)|J|$ which is exponentially unlikely in $|J|$ (see Lemma \ref{lem:compatibility}). This gives Proposition \ref{thm:OneSupport} for one particular $E\in \R$.
%$$ in particular they are nonzero on $J$ since we have a $|J|$ i.i.d.~fair potentials that we have not examined.} 

To improve this to an estimate uniform over all $E\in \R$ we expose all potentials in $\Q \setminus J$, including potentials on $P$, and obtain a finite set of size at most $n^d$ of possible eigenvalues, and apply the union bound (see Claim \ref{lem:energy-catalogue}). \\

Let us begin by setting the notation and organizing the logic of this high level proof description including the statement of the key lemmas, after which we will prove these lemmas and wrap up.

\subsubsection{Setting up the proof}

\begin{figure}[t]%[!h] 
\centering
\includegraphics[scale=0.8]{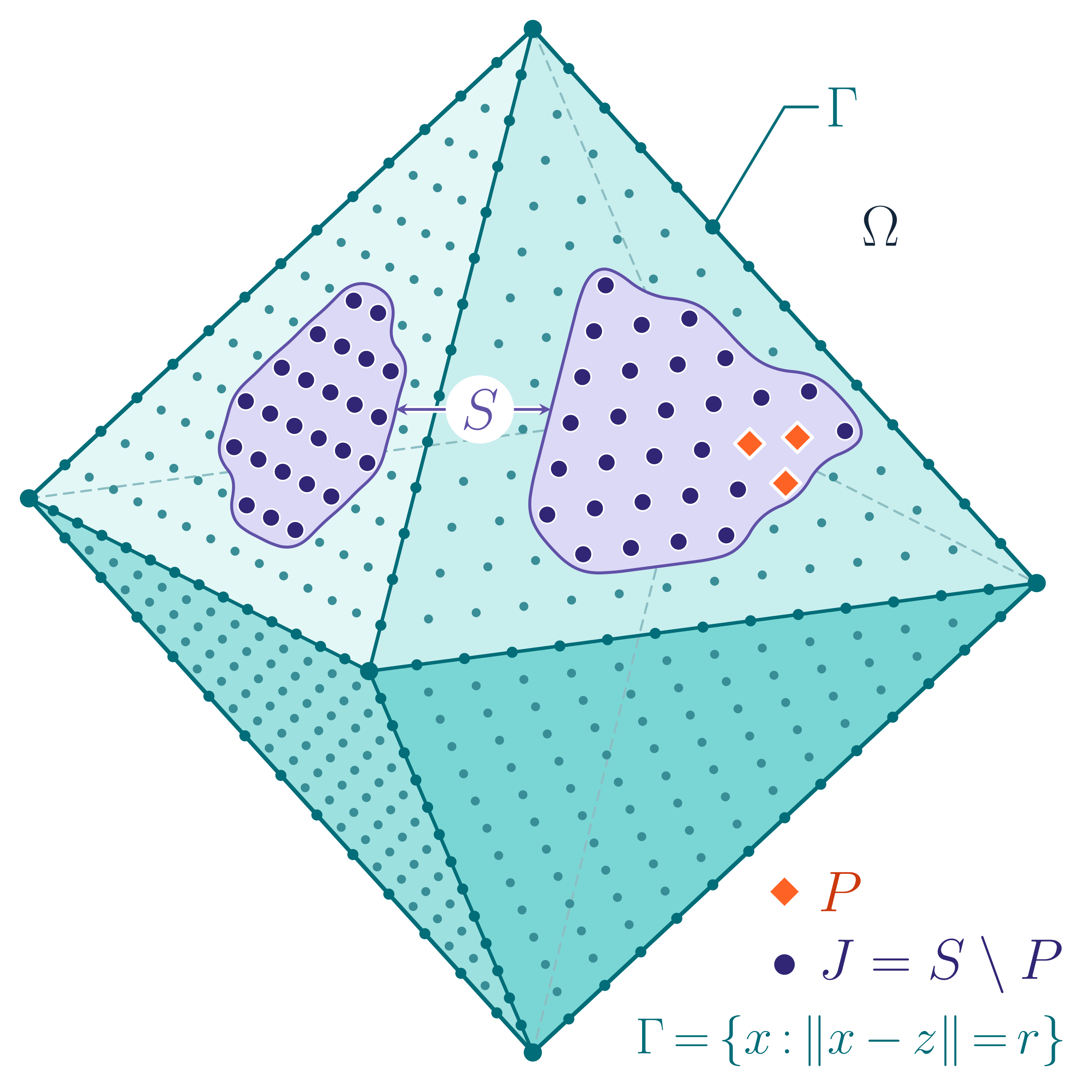}
\caption{\label{Fig:boundary} The $\ell_1$ sphere $\Gamma$ and the exterior $\Omega$. The value of functions in $\cA_{z,r}$ with support contained in $S\subset \Gamma$ are determined by their values on a much smaller set $P\subset S$.}
\end{figure}%

For the rest of the section we fix $z\in Q_n$ and an integer $r\geq 2d^2$, and abbreviate $\Gamma=\Gamma_{z,r}, \Omega=\Omega_{z,r}$ and $I=I_{z,r}$ for the $\ell_1$ sphere, its and exterior and interior, respectively, see Figure \ref{Fig:boundary}.
% define
% \[
% \Gamma
% =\{x\in Q_n:\|x-z\|_1=r\},
% \qquad
% \Omega=\{x\in Q_n:\|x-z\|_1>r\}.
% \]
Let $S\subseteq\Gamma$ be a fixed
nonempty set, and define
\[
\cA(S)
=
\{f\in\mathcal A_{z,r}:
  \operatorname{supp}f\subseteq S\}.
\]
Write
\[
s=|S|,
\qquad
D=\dim\cA(S).
\]
Choose a set $P\subseteq S$ of cardinality $D$ such that the values on $P$ determine $\cA(S)$, in other words,  the restriction map
\[
\cA(S)\longrightarrow\mathbb R^P,
\qquad f\longmapsto f|_P,
\]
is an isomorphism. Let
\[
J=S\setminus P,
\qquad m=|J|=s-D.
\]
By our choice of $P$, there exists a linear ``interpolation'' map 
\[
L:
\mathbb R^P\longrightarrow
\cA(S)\subseteq\mathbb R^\Gamma \, ,
\]
% In particular,
% \[
% R_PL=I_{\mathbb R^P},
% \qquad
% L(R_Pf)=f
% \quad(f\in\mathcal A_S).
% \]
defined as the inverse of the linear restriction map to the coordinates $P$ restricted to the subspace $\cA(s)$; alternatively,  every $f\in\mathcal A(S)$ can be
written uniquely as
\[
f=Lc,
\qquad c=f|_P\in\mathbb R^P.
\]

For the ensuing discussion, it will be technically
%It will also be 
convenient to define some matrices related to $H_\omega$. We write $H$ for $H_\omega$ and $H_\Omega$ for the principal submatrix of $H$ on the coordinates of $\Omega$. We also let
\[
C=H_{\Omega,\Gamma}
:\mathbb R^{\Gamma}\longrightarrow
 \mathbb R^\Omega
\]
be the adjacency matrix between the sphere $\Gamma$ and the exterior $\Omega$, that is 
\[
C_{yx}=
\begin{cases}
-1, & \text{if } x\sim y,\\
0,  & \text{otherwise},
\end{cases}
\qquad y\in\Omega,\quad x\in\Gamma.
\]
In particular, $C$ is deterministic since it does not contain any diagonal elements of $H$. We similarly write $C_P=H_{\Omega,P}$.

%%{while the definition is easy to extrapolate, the notation is not similar, it would have been if the previous thing was $C_\Gamma$}

Let us denote the event of Proposition \ref{thm:OneSupport} by
\[
\mathcal B_{z,r,S}
\coloneq
\left\{
\begin{array}{l}
\exists E\in\mathbb R,\ 
u\in\mathbb R^{Q_n}\setminus\{0\}:\\
H u=Eu,\quad u|_I=0,\quad
\operatorname{supp}(u|_\Gamma)=S
\end{array}
\right\}.
\]
Note that above we are suppressing some dependencies on $z,r$ for the sake of brevity. Since both the latter objects will be fixed throughout this discussion, they should not present any scope for confusion.
Towards our goal of bounding the probability of this event, we will first expose the bits on the exterior $\Omega$. For every $E\in\mathbb R$, define the random linear space
\[
Y_E
=
\{(C^Th)|_J:h\in\ker(H_\Omega-EI)\}
\subseteq\mathbb R^J \, ,
\]
that is, $Y_E$ is the subspace of values on $J$ spanned on the vectors obtained by averaging the values of each $E$-eigenfunction of $H_\Omega$ on the neighbors of every $x\in J$.
As the expert reader might already anticipate (and as will become apparent shortly), whether a given vector satisfies the eigenvalue equation at energy $E$ on $J$ is related to its membership (after multiplication by a suitable matrix involving the potentials) in the subspace $Y_E$ (after a shift since the restriction of the eigenfunction to $\Omega$ does not quite lie in $\ker(H_\Omega-EI)$). The precise statement appears later in \eqref{eq:Jconstraint}.

Note that $Y_E$ is measurable with respect to $\F_{\Omega}$, that is, to the potentials on $\Omega$. The dimension drop described earlier is the following.
\begin{lemma}
\label{lem:exterior-rank}
There exist constants $\kappa_d,c_d,C_d>0$,
depending only on $d$, such that
\[
\mathbb P\left(
    \exists E\in\mathbb R:
    \dim Y_E>(1-\kappa_d)m
\right)
\leq C_d n^d e^{-c_ds}.
\]
\end{lemma}
The proof of this will appear later Section \ref{sec:proofOfExteriorRank}.\\

The next statement shows that
%and \ref{sec:proofOfCompatibility} respectively.
exposing the potentials on $\Q\setminus J$, one can obtain a list of at most $n^d$ energies $E$ that contains all the possible eigenvalues considered in the event $\mathcal B_{z,r,S}$.
This is plausible since by hypothesis the values of the eigenfunction on $J$ are linear functions of its values on $P$. Thus, the eigenvalues of the full system are also eigenvalues of an operator acting on the coordinates excluding those in $J$.

In the following we condition on $\F_{\Q \setminus J}$ so the event of Lemma \ref{lem:exterior-rank} is measurable. Under this conditioning, the exterior operator $H_\Omega$
is fixed, as is the diagonal matrix
\[
V_P=\operatorname{diag}(2d+\delta\omega_x:x\in P).
\]
Define the square matrix 
\[
B_P=
\begin{pmatrix}
V_P & C_P^T\\
CL & H_\Omega
\end{pmatrix}
\]
on $\mathbb R^P\oplus\mathbb R^\Omega$. It is also $\F_{\Q \setminus J}$-measurable. 

Suppose now that $u$ is an eigenfunction included in the event $\mathcal B_{z,r,S}$, that is,
\[
H u=Eu,\qquad u|_I=0,\qquad
\supp(u|_\Gamma)=S \, .
\]
Since $u|_\Gamma\in\mathcal A(S)$ and $P$ is a
coordinate basis for $\mathcal A(S)$, we may write
\[
u|_\Gamma=Lc,\qquad c=u|_P\in\R^P.
\]
Writing $w=u|_\Omega$, we represent $u$ with respect
to the decomposition $Q_n=I\sqcup\Gamma\sqcup\Omega$
as
\[
u=
\begin{pmatrix}
0\\
Lc\\
w
\end{pmatrix}.
\]
By writing $H$ as a block matrix corresponding to the vertices $I, \Omega$ and $\Gamma$, and using the fact that there are no edges between $I$ and $\Omega$, we rewrite the eigenvalue equation as 
\begin{align}
H_{I,\Gamma}Lc&=0,\label{eq:inner-equations}\\
V_\Gamma Lc+C^Tw&=ELc,\label{eq:sphere-equations}\\
CLc+H_\Omega w&=Ew.\label{eq:exterior-equations}
\end{align}
The first equation holds for \emph{all} $c\in \R^P$ by definition of $\cA(S)$. We restrict the second to the coordinates of $P$ and obtain the equations
\[
\begin{cases}
V_Pc+C_P^Tw=Ec,\\
CLc+H_\Omega w=Ew \, ,
\end{cases}
\]
where $V_\Gamma=\operatorname{diag}(2d+\delta\omega_x:x\in \Gamma).$
Equivalently,
\begin{equation*}
%\label{eq:interpolation-eigenvalue}
B_P
\begin{pmatrix}
c\\
w
\end{pmatrix}
=
E
\begin{pmatrix}
c\\
w
\end{pmatrix}.
\end{equation*}
We have established the following claim. 

\begin{claim}\label{lem:energy-catalogue}
Let $\mathcal E_P$ denote the real eigenvalues of $B_P$. Then any $E\in \R$ satisfying the event $\mathcal B_{z,r,S}$ must belong to $\mathcal E_P$.
% \mathcal E_P$ contains all the eigenvalues corresponding to eigenfunctions
% included in $\mathcal B_{z,r,S}$.
\end{claim}

The space $Y_E$ of  functions on $J$ is obtained as follows. For each $E$-eigenfunction $h$ of $H_\Omega$ we simply sum its values over the neighbors of $x\in J$.
% The functions on $J$ in the space $Y_E$ are obtained by summing an $h$ over the neighbors of a vertex $x\in J$ where 
% The space $Y_E$ is obtained by summing over the neighbors at each vertex of $J$ the function $h$ which is a $E$-eigenfunctions of $H_\Omega$.
% on $J$ from $E$-eigenfunctions $h$ of $H_\Omega$.
However, such an $h$ is not the restriction to $\Omega$ of an eigenfunction of $H$. In terms of $H_\Omega$, an $E$-eigenfunction $u$ of $H$ will satisfy 
$$ (H_\Omega-EI)u_{|\Omega}=-C Lc \, ,$$
for some unknown $c\in \R^P$.
Now, for the eigenvalue equation to hold everywhere, in particular on $J$, the diagonal effect must match the neighbor effect at sites in $J$. To conveniently account for this, let us introduce the following definition.

%We need to keep the vector $c$.

Let
\[
W_E=
\left\{
\big(c,(C^Tw)|_J\big):
(c,w)\in\ker(B_P-EI)
\right\}
\subseteq\mathbb R^P\oplus\mathbb R^J \, ,
\]
which is measurable with respect to $\F_{\Q\setminus J}$ (but not with respect to $\F_{\Omega}$ as $Y_E$ is). It is also quite easy to see that $W_E$ has almost the same dimension as $Y_E$. Indeed, if $(0,w)\in \ker(B_P-EI)$, then by definition of $B_P$ we have $(H_\Omega-EI)w=0$, hence $(C^T w)|_J\in Y_E$. We deduce that
\begin{equation}
\label{eq:visible-parameter-dimension}
\dim W_E\leq D +\dim Y_E.
\end{equation}

We have now completed the setup and are ready to show that the compatibility of the exterior eigenfunction with the values on $J$ occurs with very small probability. Suppose now that there exists an eigenfunction $u$ counted
in $\mathcal B_{z,r,S}$ with energy $E\in \R$. Again denote $u_{|\Gamma}=Lc$ for some $c \in \R^P$ and $w=u_{|\Omega}$. 
By Claim \ref{lem:energy-catalogue}, the vector $v=\big(c,(C^Tw)|_J\big)$ belongs to $W_E$. The eigenfunction equations on $J$ give
\begin{equation}\label{eq:Jconstraint}
(2d+\delta\omega_x-E)(Lc)(x)
+C^Tw(x)=0,
\qquad x\in J.
\end{equation}
and additionally, since $\supp L c = S$ and $J\subset S$, we have that $Lc(x)\neq 0$ for every $x\in J$. 

Therefore, if we define the linear maps 
\[
f,g_E:W_E\longrightarrow\mathbb R^J
\]
by
\[
f(c,y)(x)=(Lc)(x),
\qquad x\in J,
\]
and
\[
g_E(c,y)(x)=(E-2d)(Lc)(x)-C^Tw(x),
\qquad x\in J \, ,
\]
then it follows that
\begin{equation}
\label{eq:reduced-compatibility}
\delta\operatorname{diag}(\omega|_J)f(v)=g_E(v) \, ,
\end{equation}
and 
\begin{equation}
\label{eq:reduced-nonvanishing}
f(v)(x)\neq 0
\qquad\text{for every }x\in J.
\end{equation}
Equations
\eqref{eq:reduced-compatibility} and
\eqref{eq:reduced-nonvanishing} are very unlikely to hold together as the following shows.

\begin{lemma}
\label{lem:compatibility}
Let $W$ be a real vector space of finite dimension
$h\geq 1$, and let
\[
f,g:W\longrightarrow\mathbb R^m
\]
be linear maps, where $m\geq 1$.
Fix $\delta\neq 0$.
Then the number of strings $\omega\in\{0,1\}^m$
for which there exists $v\in W$ satisfying
\begin{equation}\label{eq:compatibility}
f(v)_j\neq 0 \textrm{ and }\delta \omega_j f(v)_j = g(v)_j \qquad (1\leq j\leq m)
\end{equation}
is at most $2^{h-1}$.
% In particular, if the coordinates of $\omega$
% are independent fair Bernoulli variables, then
% \[
% \mathbb P\left(
% \exists v\in W:
% \begin{array}{l}
% f_j(v)\neq 0 \quad (1\leq j\leq m),\\
% \delta\operatorname{diag}(\omega)f(v)=g(v)
% \end{array}
% \right)
% \leq 2^{h-1-m}.
% \]
\end{lemma}

We are now ready to complete the proof of Proposition \ref{thm:OneSupport} given Lemmas \ref{lem:exterior-rank} and \ref{lem:compatibility}. After providing the proof we will prove these lemmas in Sections \ref{sec:proofOfExteriorRank} and \ref{sec:proofOfCompatibility} respectively.

\subsubsection{{\bf Proof of Proposition \ref{thm:OneSupport}}}

The first assertion of Proposition \ref{thm:NumberOfSupports} gives
\[
D \leq {d^2 s \over r} \, .
\]
As long as $r\geq 2d^2$ we get that $m=s-D \geq s/2$. Recall the notation before Lemma \ref{lem:exterior-rank} and denote by $\mathcal G_{z,r,S}$ the event
$$ \mathcal G_{z,r,S} = \Big \{ \forall E\in \R \, \,\dim Y_E\leq (1-\kappa_d)m \Big \} \, ,$$
so that $\PP(\mathcal G_{z,r,S})\geq 1- C_d n^d e^{-c_ds}$ by Lemma \ref{lem:exterior-rank}. This event is measurable with respect to $\F_\Omega$ only. Note that this probability bound matches that of Proposition \ref{thm:OneSupport}, so we may just assume it occurs. Therefore we may condition on $\F_{\Q \setminus J}$ and that $\mathcal G_{z,r,S}$ holds. On this event, by \eqref{eq:visible-parameter-dimension} we have that 
$$ \dim W_E \leq D + (1-\kappa_d)m \leq (1+\kappa_d){d^2s \over r} + (1-\kappa_d)s \leq (1-\kappa_d')s\, .$$
as long as $r\geq r_d$ for some positive $r_d,\kappa_d'$ that depend only on $d$. Next, by Claim~\ref{lem:energy-catalogue}, conditioned on $\F_{\Q \setminus J}$, every possible eigenvalue corresponding to an eigenvector of $H$ that is included in $\mathcal B_{z,r,S}$,  belongs to $\mathcal E_P$ and
$|\mathcal E_P|\leq n^d$.
We take a union bound over these energies. Since \eqref{eq:reduced-compatibility} and \eqref{eq:reduced-nonvanishing} imply the compatibility \eqref{eq:compatibility}, Lemma \ref{lem:compatibility} implies that 
on $\mathcal G_{z,r,S}$ we have
\[
\begin{aligned}
\mathbb P(\mathcal B_{z,r,S}\mid\mathcal F_{\Q \setminus J}, \mathcal G_{z,r,S})
\leq \sum_{E \in \mathcal E _P} 2^{\dim W_E -1 -m} \leq n^d e^{-\kappa''_d s} \, .
\end{aligned}
\]
for some other $\kappa''_d>0$ which also depend only on $d$. This concludes the proof. \qed

\subsubsection{Proof of Lemma \ref{lem:exterior-rank}}\label{sec:proofOfExteriorRank}

The proof will rely on the following general result. 

\begin{proposition}
\label{thm:visible-rank}
Let $A\in\mathbb R^{N\times N}$ be a deterministic
symmetric matrix and let
\[
H=A+\delta\operatorname{diag}(\omega_1,\ldots,\omega_N),
\]
where $\delta\neq 0$ and $\omega_1,\ldots,\omega_N$ are
independent fair Bernoulli random variables.
Let $B\in\mathbb R^{m\times N}$ be a deterministic
matrix, each of whose rows has at most $b$ nonzero
entries, where $b\geq 1$. For $E\in\mathbb R$, define
\begin{equation}\label{eq:operatoronkernel}
\tau(E)=\dim \big \{ Bv : v\in \ker(H-EI) \big \} \, .
\end{equation}
Then there exist constants $\kappa_b,c_b,C_b>0$,
depending only on $b$, such that
\[
\mathbb P\left(
    \exists E\in\mathbb R:
    \tau(E)>(1-\kappa_b)m
\right)
\leq C_b N e^{-c_bm}.
\]
%The constants are uniform in $A,B,N,m$ and $\delta>0$.
\end{proposition}
While the above statement might appear somewhat technical, the key observation underlying it is the following. For any fixed energy $E$, with probability bounded below by a positive constant depending only on $b$, every vector in $\ker(H-EI)$ vanishes on the support of a given row of \(B\) (note that this is reminiscent of the argument appearing in \eqref{eq:rankonekernel}). Hence, the corresponding coordinate of every vector on the RHS of \eqref{eq:operatoronkernel} vanishes, leading to a reduction in the expected dimension. The latter, along with the Lipschitz dependence of the dimension on the underlying potentials, allows us to appeal to a standard concentration inequality to obtain the desired probability bound. 
Handling all possible energies is carried out in a way similar to Claim \ref{lem:energy-catalogue}, where revealing a part of the noise forces  all possible eigenvalues to lie in a set of cardinality at most $N$, leading to the factor of $N$ in the above bound incurred by taking a union.

%While technical looking in nature, the key reason underlying the above statement is that with a probability depending only on $b,$ the support of a given row of $B$ is disjoint from that of $\ker(H-EI).$ Hence, the corresponding entry of each vector on the RHS in \eqref{eq:operatoronkernel} vanishes, and consequently leads to a dimension reduction.  Note that this is reminiscent of the argument appearing in \eqref{eq:rankonekernel}. The latter along with the Lipschitz dependence of the dimension on the underlying potentials allow us to appeal to a standard concentration inequality to get the probability bound. Handling all possible energies is carried out in a way similar to Claim \ref{lem:energy-catalogue}, where revealing a part of the noise forces  all possible eigenvalues to lie in a set of size at most $N.$
%}
%reasoning record an elementary observation (which was also
\begin{proof}
We start by recalling the just alluded to reasoning in  \eqref{eq:rankonekernel} used in the proof of Corollary \ref{cor:multiplicity} (see Section \ref{sec:multiplicity}) concerning
rank-one diagonal perturbations. Let $M$ be a real
symmetric matrix and suppose that there exists
$v\in\ker M$ with $v_i\neq 0$. Then, for every
$t\neq 0$,
\begin{equation}
\label{eq:kernel-rank-one}
\ker(M+te_ie_i^T)=\ker M\cap e_i^\perp.
\end{equation}
Indeed, if $w\in\ker(M+te_ie_i^T)$, since $M$ is symmetric,
\[
0=\langle v,(M+te_ie_i^T)w\rangle
  =tv_iw_i.
\]
Thus $w_i=0$ and consequently $Mw=0$.
The reverse inclusion is immediate.

\medskip
\noindent
\textbf{Step 1.}
Fix $E\in\mathbb R$ and a coordinate subset
$G\subseteq\{1,\ldots,N\}$.
Condition on all Bernoulli variables outside $G$. Among the $2^{|G|}$ possible assignments of the
variables on $G$, choose one maximizing
$\operatorname{rank}(H-EI)$.
We claim that, for this assignment,
\[
v|_G=0
\qquad\text{for every }v\in\ker(H-EI).
\]
Otherwise, there exist $v\in\ker(H-EI)$ and $i\in G$
such that $v_i\neq 0$.
Flipping the Bernoulli variable at $i$ replaces $H$
by
\[
H'=H\pm\delta e_ie_i^T.
\]
By \eqref{eq:kernel-rank-one},
\[
\dim\ker(H'-EI)=\dim\ker(H-EI)-1,
\]
contradicting the maximality of
$\operatorname{rank}(H-EI)$ by rank-nullity. Since every assignment on $G$ has probability
$2^{-|G|}$, we conclude that
\begin{equation}
\label{eq:local-vanishing}
\mathbb P\left(
    v|_G=0\text{ for every }v\in\ker(H-EI)
    \,\middle|\,\omega|_{G^c}
\right)
\geq 2^{-|G|}.
\end{equation}

%\medskip
\noindent
\textbf{Step 2.}
%A fixed-energy rank estimate.}
Set $p=2^{-b}$.
For $1\leq k\leq m$, let $B_k$ be the matrix
consisting of the first $k$ rows of $B$. In what follows, for a linear subspace $U\subset \R^N$ we slightly abuse notation and write $B U$ for $\{Bu: u\in U\}$ and similarly $B_k U$. Define
\[
\tau_k(E)=\dim B_k\ker(H-EI).
\]
For $1\leq j\leq k$, write $G_j$ for the non-zero coordinates of the $j$-th row of $B$, that is,
\[
G_j:=\{i:B_{ji}\neq 0\},
\qquad
U:=\bigcup_{j=1}^k G_j.
\]
By our assumption on $B$,
\[
|G_j|\leq b,\qquad |U|\leq bk.
\]

Condition on all Bernoulli variables outside $U$.
By \eqref{eq:local-vanishing},
for each $1\leq j\leq k$,
\[
\mathbb P\left(
    v|_{G_j}=0\text{ for every }v\in\ker(H-EI)
    \,\middle|\,\omega|_{U^c}
\right)
\geq p.
\]
On this event, the $j$-th coordinate of every vector
in $B_k\ker(H-EI)$ vanishes. Thus, for any $1 \leq j\leq k$, with probability at least $p$ the $j$-th coordinate does \emph{not} belong to $\supp (B_k\ker(H-EI))$. Since the dimension of a subspace is at most the
cardinality of its support, linearity of expectation
gives
\begin{equation}
\label{eq:expected-visible-rank}
\mathbb E\left[
    \tau_k(E)\mid\omega|_{U^c}
\right]
\leq (1-p)k.
\end{equation}

We next observe that changing a single Bernoulli
variable changes $\tau_k(E)$ by at most one.
Indeed, let $H'$ be obtained from $H$ by flipping
the variable at coordinate $i$, and write
\[
K=\ker(H-EI),\qquad K'=\ker(H'-EI).
\]
Since $H'-H=\pm\delta e_ie_i^T$, we have
\[
K\cap e_i^\perp=K'\cap e_i^\perp=:K_0.
\]
The space $K_0$ has codimension at most one in
both $K$ and $K'$.
Consequently,
\[
\dim B_kK_0\leq\dim B_kK
    \leq\dim B_kK_0+1,
\]
and the same inequalities hold with $K$ replaced
by $K'$. Hence
\[
\left|\dim B_kK-\dim B_kK'\right|\leq 1.
\]

Conditional on $\omega|_{U^c}$, the quantity
$\tau_k(E)$ is therefore a function of at most $bk$
independent Bernoulli variables, with bounded
differences at most one.
Applying the bounded-differences inequality together
with \eqref{eq:expected-visible-rank}, we obtain
\begin{equation}
\label{eq:fixed-energy-visible-rank}
\mathbb P\Big(
    \tau_k(E)>(1-p/2)k
    \,\,\, \Big | \,\,\,\omega|_{U^c}
\Big)\leq
\exp\left(-\frac{p^2k}{2b}\right)\, .
\end{equation}
%If $U=\varnothing$, the estimate holds trivially.

\medskip
\noindent
\textbf{Step 3: Uniformity in energy.}
Assume that $m\geq 4b$ and set
\[
k=\left\lfloor\frac{m}{2b}\right\rfloor,
\qquad
\kappa_b=\frac{p}{8b}.
\]
Then
\[
k\geq\frac{m}{4b},
\qquad
|U|\leq bk\leq\frac m2.
\]

Condition on all Bernoulli variables outside $U$.
Suppose that for some $E\in\mathbb R$,
\begin{equation}
\label{eq:excessive-visible-rank}
\tau(E)>(1-\kappa_b)m.
\end{equation}
Since
\[
\dim\ker(H-EI)\geq\tau(E)> \frac m2\geq |U|,
\]
the linear map restricting the vectors of $\ker(H-EI)$ to the coordinates in $U$ has a nontrivial kernel.
Thus there exists a nonzero $v\in\ker(H-EI)$
such that $v|_U=0$.
Restricting the equation $Hv=Ev$ to $U^c$ gives
\[
H_{U^c}v|_{U^c}=Ev|_{U^c},
\]
where $H_{U^c}$ is the submatrix
of $H$ with rows and columns indexed by $U^c$.
Since $v|_{U^c}\neq 0$, it follows that $E$ is an eigenvalue of $H_{U^c}$. 
% \begin{equation}
% \label{eq:visible-rank-catalogue}
% E\in\operatorname{spec}(H_{U^c}).
% \end{equation}
Since we condition on all Bernoulli variables outside $U$, the eigenvalues of $H_{U^c}$ are deterministic and there are at most $N$ of them. 
% Under our conditioning, the eigenvalue  is fixed
% and contains at most $N$ distinct energies.

On the other hand, since $B_k$ consists of the
first $k$ rows of $B$,
\[
\tau(E)\leq\tau_k(E)+m-k.
\]
Together with \eqref{eq:excessive-visible-rank},
this implies
\[
\tau_k(E)>k-\kappa_bm
          \geq (1-p/2)k,
\]
where the last inequality follows from
$k\geq m/(4b)$. Thus, under our conditioning, 
\[
\big \{\exists E\in\mathbb R:
        \tau(E)>(1-\kappa_b)m \big \} \subseteq
\bigcup_{E\in\operatorname{spec}(H_{U^c})}
\big \{\tau_k(E)>(1-p/2)k \big \}\, .
\]
Applying \eqref{eq:fixed-energy-visible-rank} and $k\geq m/4b$ 
to each of these eigenvalues and taking
a union bound gives,
\[
\mathbb P\big (
    \exists E\in\mathbb R:
    \tau(E)>(1-\kappa_b)m
    \,\,\big |\,\,\omega|_{U^c}
\big )
\leq N\exp\left(-\frac{p^2m}{8b^2}\right) \, .
\]
Averaging over the conditioning proves the desired
estimate for $m\geq 4b$, with $c_b=\frac{p^2}{8b^2}$. Increasing the constant $C_b$ covers the remaining
cases $m<4b$.
\end{proof}

Lemma \ref{lem:exterior-rank} follows from this theorem by simply choosing the matrix $B$ to be the adjacency matrix between $\Omega$ and $J$.

\begin{proof}[{Proof of Lemma \ref{lem:exterior-rank}}]
By Proposition \ref{thm:NumberOfSupports}, $D\leq\frac{d^2s}{r}$ and since  $r\geq 2d^2$, it follows that
$m=s-D\geq s/2$. We apply Proposition~\ref{thm:visible-rank} to the
exterior operator $H_\Omega$ with 
$N=|\Omega|\leq n^d$. 
The exterior operator has the form
\[
H_\Omega
=A_\Omega+\delta\operatorname{diag}
                 (\omega_y:y\in\Omega),
\]
where $A_\Omega$ is deterministic and symmetric,
and the variables $(\omega_y)_{y\in\Omega}$
are independent fair Bernoulli variables. For the matrix $B$ in
Proposition~\ref{thm:visible-rank},  we choose
\[
B=H_{J,\Omega}
:\mathbb R^\Omega\longrightarrow\mathbb R^J.
\]
Explicitly, its entries are
\[
B_{xy}=
\begin{cases}
-1,& \|x-y\|_1=1,\\
0,& \text{otherwise},
\end{cases}
\qquad x\in J,\quad y\in\Omega.
\]
In particular, $B$ is deterministic, and each
of its rows contains at most $2d$ nonzero entries, hence we can take $b=2d$ in Proposition~\ref{thm:visible-rank}. By symmetry of $H$, we have
\[
Bh=(C^Th)|_J
\qquad\text{for every }h\in\mathbb R^\Omega.
\]
Consequently, the quantity $\tau(E)$ of 
Proposition~\ref{thm:visible-rank} is precisely
\[
\tau(E)
=\dim B\ker(H_\Omega-EI)
=\dim Y_E.
\]

Applying Proposition~\ref{thm:visible-rank} with
these choices gives
\[
\mathbb P\left(
    \exists E\in\mathbb R:
    \dim Y_E>(1-\kappa_{2d})m
\right)
\leq C_{2d}|\Omega|e^{-c_{2d}m}
\leq C_{2d}n^d e^{-c_{2d}s/2} \, ,
\]
as desired. \end{proof}

The final task before quickly deducing Theorem \ref{thm:noZeroBalls} is to prove Lemma \ref{lem:compatibility}. This relies on the fact that whenever a bit can take both possible values and still satisfy \eqref{eq:compatibility}, the dimension of the collection of possible vectors $v$ drops by one, leading to at most $h-1$ possible branchings in an appropriately constructed decision tree.

\subsubsection{Proof of Lemma \ref{lem:compatibility}} \label{sec:proofOfCompatibility}
Let $\mathcal C\subseteq\{0,1\}^m$ denote the set of 
strings for which there exists $v\in W$ such that \eqref{eq:compatibility} holds. Assume that $\mathcal C\ne\emptyset$. Consider the rooted tree whose vertices at level $k$
are the prefixes $(\omega_1,\ldots,\omega_k)$ of strings in
$\mathcal C$. The root is the empty prefix, and the children
of a vertex are obtained by appending either $0$ or $1$,
provided that the resulting prefix admits a compatible
completion. In particular, the leaves of the tree are
precisely the strings in $\mathcal C$ and the out-degree of each nonleaf vertex of the tree is either $1$ or $2$.

To each vertex $\alpha=(\alpha_1,\ldots,\alpha_k)$ associate
the linear subspace
\[
W_\alpha
=
\big\{v\in W:
g_j(v)=\delta\alpha_j f_j(v)
\text{ for all }1\le j\le k\big\}.
\]
For the root, we set $W_\emptyset=W$.
Since every prefix in the tree admits a 
completion to a string in $\mathcal C$, each $W_\alpha$ contains a vector $v$ such that
$f_j(v)\ne 0$ for all $1\le j\le m$. In particular,
$\dim W_\alpha\ge 1$.

We claim that whenever a vertex has two children, passing
to either child decreases the dimension by one.
Indeed, suppose that $\alpha=(\alpha_1,\ldots,\alpha_k)$
has two children, denoted by $\alpha0$ and $\alpha1$.
Since both children have a completion to a string in $\mathcal C$, there
exist vectors
\[
v_0\in W_{\alpha0},
\qquad
v_1\in W_{\alpha1},
\]
with $f_{k+1}(v_0)\ne 0$ and $f_{k+1}(v_1)\ne 0$.
By definition,
\[
g_{k+1}(v_0)=0,
\qquad
g_{k+1}(v_1)=\delta f_{k+1}(v_1)\ne 0.
\]
Thus $v_1\notin W_{\alpha0}$ and
$v_0\notin W_{\alpha1}$. Consequently, both
$W_{\alpha0}$ and $W_{\alpha1}$ are proper subspaces
of $W_\alpha$. Since each is obtained from $W_\alpha$
by imposing a single additional linear equation, we have
\[
\dim W_{\alpha0}
=
\dim W_{\alpha1}
=
\dim W_\alpha-1.
\]

Hence, every branching in the tree  decreases
the dimension by one, while at all other steps the
dimension cannot increase. Since the dimension at the
root is $h$ and the dimension at every leaf is at least
one, every path from the root to a leaf contains at most $h-1$
branching vertices. By induction on $h$, the number of leaves is at most $2^{h-1}$, as desired. \qed

All that remains is to finish off the short proof of Theorem \ref{thm:noZeroBalls}, combining the ingredients developed so far.
\subsection{Proof of Theorem \ref{thm:noZeroBalls}} \label{sec:proofOfNoZeroBalls} 

Let $d_1(x,y)$ denote the $\ell_1$ distance between vertices $x$ and $y$ in $\Q$. As usual, for two subsets $A,B$ of $Q_n$ write $d_1(A,B)=\inf_{x\in A, y\in B}d_1(x,y)$. 

Fix $R\geq 1$. If there exists an eigenfunction $u$ of $H_\omega$ and $z\in \Q$ such that $u=0$ on $B(z,R)$, then there must exist $r\geq R$ which is the largest zero ball, in other words, there exists $r\geq R$ such that $d_1(z,\supp u)=r$. It is immediate to see that the restriction of such a function to $\Gamma_{z,r}$ must belong to $\cA_{z,r}$. The restriction's support is therefore a set $S\subset \Gamma_{z,r}$. Put $|S|=s$. By the second assertion of Proposition \ref{thm:NumberOfSupports}, we have $s\geq r/d^2$ and the number of possible $S$'s is at most $\exp(C_d r^{-1} s \log(r))$. Together with Proposition \ref{thm:OneSupport} and the union bound, we may bound the probability of the event in Theorem \ref{thm:noZeroBalls} by
$$ C_d n^d \sum_{z\in \Q} \sum_{r \geq R} \sum_{s \geq r/d^2} \exp(C_d r^{-1} s \log(r) - c_d s) \, .$$
The sum over $z$ gives us another factor of $n^d$. When $R$ is large enough (forcing $r$ to be large as well) $C_dr^{-1}\log(r)\leq c_d/2$ and so the sum over $s$ is at most $\exp(-c_d' r)$ for some other constant $c_d'>0$ which depends only on $d$. This shows that the sum above is bounded by 
$$ C_d n^{2d} e^{-c_d'R} \, ,$$
as required.
\qed 

\section*{Acknowledgements} Part of this work was conducted while SG and AN were long term participants in the program `Spectral Theory Beyond Graphs' at the Simons Institute for the Theory of Computing, Berkeley, in Fall 2026.  SG's research was partially supported by NSF grants 1945172 and 2553225 as well as a grant from the Miller Institute.  AN was also supported by ERC consolidator grant 101001124 (UniversalMap) and ISF grant 898/23.
This work was supported in part by ChatGPT for Academic Researchers program.

\bibliographystyle{abbrv}
\bibliography{schrodinger}

% \begin{thebibliography}{9}

% \bibitem{Erdos}
% P.~Erd\H{o}s,
% \emph{On a lemma of Littlewood and Offord},
% Bull. Amer. Math. Soc. \textbf{51} (1945), 898--902.

% \end{thebibliography}
\end{document}